\documentclass{amsart}

\usepackage{amsthm} 
\usepackage{amsmath} 
\usepackage{amssymb} 
\usepackage{mathtools} 
\usepackage{derivative}

\usepackage{graphicx}
\usepackage{xspace}
\usepackage[all]{xy}
\usepackage{pinlabel}
\usepackage{enumerate}
\usepackage{thmtools}

\usepackage{bbm}
\usepackage{xfrac}

\usepackage[margin=1.3in]{geometry}

\usepackage[dvipsnames]{xcolor}

\usepackage{tikz}
\usetikzlibrary{calc,through,backgrounds, arrows}
\usetikzlibrary{decorations.pathmorphing, decorations.pathreplacing,positioning,fit}

\DeclareMathOperator{\Gen}{Gen}

\newcommand{\singlesc}{{%
		\mkern2mu%
		\mathrel{%
			\begin{tikzpicture}[baseline=-0.5ex]%
				
				\tikzstyle{vertex} =[circle,draw,fill=black,thick, inner sep=0pt,minimum size= .2 mm]
				
				\node [vertex] (x) at (0,0) {};
				\node [vertex] (y) at (.18,0) {};
				
				\draw (x) -- (y);%
				
			\end{tikzpicture}%
		}%
		\mkern2mu%
}}

\newcommand{\cherry}{{%
		\begin{tikzpicture}%
			
			\tikzstyle{vertex} =[circle,draw,fill=black,thick, inner sep=0pt,minimum size= .2 mm]
			
			\node [vertex] (x) at (0,0)  {};
			\node [vertex] (y) at (-.06,-.1)  {};
			\node [vertex] (z) at (0.06,-0.1)  {};
			
			\draw (y) -- (x) -- (z);%
		\end{tikzpicture}%
}}

\newcommand{\midthreeline}{\raisebox{0.5ex}{\threeline}}
\newcommand{\threeline}{{%
		\begin{tikzpicture}%
			
			\tikzstyle{vertex} =[circle,draw,fill=black,thick, inner sep=0pt,minimum size= .2 mm]
			
			\node [vertex] (x) at (0,0)  {};
			\node [vertex] (y) at (-.1,0)  {};
			\node [vertex] (z) at (0.1,0)  {};
			
			\draw (y) -- (x) -- (z);%
		\end{tikzpicture}%
}}

\newcommand{\homsc}{{%
		\begin{tikzpicture}%
			
			\tikzstyle{vertex} =[circle,draw,fill=black,thick, inner sep=0pt,minimum size= .2 mm]
			
			\node [vertex] (x) at (0,0)  {};
			\node [vertex] (y) at (0.2,0)  {};
			
			\draw (x) to [bend right] (y);
			\draw (y) to [bend right] (x);%
		\end{tikzpicture}%
}}

\newcommand{\anyloop}{{%
		\begin{tikzpicture}%
			\tikzstyle{vertex} =[circle,draw,fill=black,thick, inner sep=0pt,minimum size= .3 mm]
			
			\clip (-0.22,-0.11) rectangle (0.03, 0.11);
			
			\node [vertex] (x) at (0,0)  {};
			
			\draw (x) arc (0:360:0.1);%
		\end{tikzpicture}%
}}

\newcommand{\closedgeod}{{%
		\begin{tikzpicture}%
			
			\tikzstyle{vertex} =[circle,draw,fill=black,thick, inner sep=0pt,minimum size= .3 mm]
			
			\clip (-0.12,-0.11) rectangle (0.13, 0.11);
			
			\node [vertex] (x) at (0.1,0)  {};
			
			\draw (-115:0.1) arc (-115:115:0.1);
			\draw[densely dotted] (115:0.1) arc (115:245:0.1);
			
		\end{tikzpicture}%
}}

\usepackage{hyperref}
\usepackage[noabbrev, capitalize]{cleveref}

\newcommand{\calB}{\mathcal{B}}
\newcommand{\calC}{\mathcal{C}}
\newcommand{\calD}{\mathcal{D}}
\newcommand{\calE}{\mathcal{E}}

\newcommand{\calH}{\mathcal{H}}

\newcommand{\calN}{\mathcal{N}}
\newcommand{\calO}{\mathcal{O}}
\newcommand{\calP}{\mathcal{P}}

\newcommand{\calS}{\mathcal{S}}

\newcommand{\calV}{\mathcal{V}}  

\newcommand{\calY}{\mathcal{Y}}
\newcommand{\calZ}{\mathcal{Z}}

\newcommand{\CC}{\mathbb{C}}
\newcommand{\DD}{\mathbb{D}}
\newcommand{\EE}{\mathbb{E}}

\newcommand{\NN}{\mathbb{N}}

\newcommand{\PP}{\mathbb{P}}

\newcommand{\RR}{\mathbb{R}}

\newcommand{\ZZ}{\mathbb{Z}}

\newtheorem{theorem}{Theorem}[section]
\newtheorem{proposition}[theorem]{Proposition}
\newtheorem{corollary}[theorem]{Corollary}
\newtheorem{lemma}[theorem]{Lemma}

\theoremstyle{definition}
\newtheorem{definition}[theorem]{Definition}

\newtheorem*{claim*}{Claim}

\newtheorem{example}[theorem]{Example}

\newtheorem*{question*}{Question}
\newtheorem*{answer*}{Answer}
\newtheorem*{application*}{Application}

\theoremstyle{remark}
\newtheorem{remark}[theorem]{Remark}
\newtheorem*{remark*}{Remark}

\DeclareMathOperator{\Vol}{Vol}
\DeclareMathOperator{\Area}{Area}
\DeclareMathOperator{\Cone}{Cone}
\DeclareMathOperator{\inj}{inj}

\newcommand{\SL}{\ensuremath{\operatorname{SL}}\xspace} 
 
\newcommand{\param}{{\mathchoice{\mkern1mu\mbox{\raise2.2pt\hbox{$
					\centerdot$}}
			\mkern1mu}{\mkern1mu\mbox{\raise2.2pt\hbox{$\centerdot$}}\mkern1mu}{
			\mkern1.5mu\centerdot\mkern1.5mu}{\mkern1.5mu\centerdot\mkern1.5mu}}}

\DeclarePairedDelimiter\abs{\lvert}{\rvert}

\renewcommand{\setminus}{{\smallsetminus}}

\newcommand{\from}{\colon\thinspace}

\newcommand{\Hgen}{{\calH_{\rm Gen}}}

\newcommand{\dd}{\odif}
\newcommand{\dVol}{\odif{\mathord{\Vol}}}
\newcommand{\PPP}{\operatorname{PPP}}
\newcommand{\Bad}{\operatorname{Bad}}

\tikzset{
	saddle style/.style={very thick},
	ghost style/.style={very thick,densely dashed},
	edgelabel/.style={font=\footnotesize},
	anglelabel/.style={font=\footnotesize, text=red}
}

\usepackage{csquotes}

\MakeOuterQuote{"}
\DeclareMathOperator{\diam}{diam}
\DeclareMathOperator{\hol}{hol}

\hypersetup{hypertexnames=false}

\begin{document}
\sloppy \raggedbottom 
\title[Clusters of zeros on random translation surfaces]{Clusters of zeros on random translation surfaces of large genus}

 \author   {Richard Cao}
 \address{Department of Mathematics, University of Toronto, Toronto, ON}
 \email{rcao@math.toronto.edu}
  
 \author   {Amaranta Martinez de la Rosa}
 \address{Department of Mathematics, University of Toronto, Toronto, ON}
 \email{amaranta.martinezdelarosa@mail.utoronto.ca}

 \date{\today}

\begin{abstract}
We consider the set of $q$--clusters of zeros in a random surface of large genus in the principal stratum of abelian differentials. Each isolated $q$--cluster is modelled by a polynomial translation plane, so the isolated $q$--clusters of a random surface form a point process on the space of such planes. We show that, after rescaling by $g^{q/(2q-2)}$, this point process converges to a Poisson point process whose intensity is an explicit multiple of a Masur--Veech measure. For $q=2$ this recovers the result of Masur--Rafi--Randecker on short saddle connections. As an application, we compute the limiting distribution of the lengths of $3$--clusters, separately for the triangle and line configurations.
\end{abstract}

\maketitle
\enlargethispage{7pt}

\section{Introduction}\label{sec:intro}

\subsection{Context and main results}

For random hyperbolic surfaces of large genus, major advances have been made in understanding the local geometry, diameter, short geodesics, and spectral gaps; see \cite{Mirz19,anan2025,Monk_2022, mirz,mirz13,Nie_2023}. Corresponding questions for random translation surfaces are less well understood. A translation surface is flat away from finitely many cone singularities corresponding to the zeros of the holomorphic $1$--form, and short saddle connections, the geodesic segments joining zeros, give a local picture analogous to that given by short closed geodesics on hyperbolic surfaces. We hope that a better understanding of the local picture around zeros will be useful for understanding the global geometry, as in the hyperbolic setting where the length statistics of closed geodesics are an essential ingredient in the results on the diameter and the spectral gap.

A \emph{translation surface} is a pair $(X,\omega)$ consisting of a closed Riemann surface $X$ and a nonzero holomorphic $1$--form $\omega$ on $X$. For each genus $g$, let $\calH_g=\calH_g(\kappa)$ be the stratum of unit-area translation surfaces with named zeros of orders $\kappa=(m_1,\dots,m_n)$. We equip $\calH_g$ with its finite Masur--Veech measure \cite{masur82,veech82}. For every measurable subset $A\subset\calH_g$, write the normalized Masur-Veech measure as
\[
\PP_g(A)=\Vol(A)/\Vol(\calH_g).
\]
By a random translation surface in $\calH_g$, we mean a surface chosen according to $\PP_g$.

Fix $M>0$. We consider translation surfaces picked from an $M$--bounded stratum, which is a stratum $\calH_g(\kappa)$ where \[\kappa=(\beta_1,\dots,\beta_j,1,\dots,1),\quad \beta_1+\cdots+\beta_j<M, \quad \beta_i\geq 2.\] 

To measure the size of geometric features, such as the lengths of all closed geodesics or saddle connections on a surface, we may consider a function which maps a surface $S$ to a discrete multiset in $\RR_{>0}$. When we pick the surface at random, say according to the normalized Weil--Petersson measure on the moduli space of hyperbolic surfaces, or the normalized Masur--Veech measure on $\calH_g$, we get a random discrete multiset in $\RR_{>0}$. 
We associate to such a multiset $U$ the counting measure $\nu_U=\sum_{x\in U}\delta_x$, with points counted with multiplicity. For an interval $I\subset\RR_{>0}$, $\nu_U(I)$ counts the number of points of $U$ lying in $I$. When $U$ is random, the associated counting measure is a point process on $\RR_{>0}$.

For a locally compact, second-countable Hausdorff space $E$, let $\calN(E)$ be the space of locally finite counting measures on $E$ equipped with the vague topology. This is the weakest topology for which the maps $\nu\mapsto\int f\,\dd\nu$ are continuous for every $f\in C_c(E)$. Thus,
\[
\nu_n\to\nu
\iff
\int f\,\dd\nu_n\to\int f\,\dd\nu
\qquad \text{for every } f\in C_c(E).
\]
A point process on $E$ is a random element of $\calN(E)$, and for point processes $\Xi_g$ and $\Xi$ on $E$ we write $\Xi_g\Longrightarrow\Xi$ in $\calN(E)$ if their laws converge weakly with respect to the vague topology, that is, $\EE F(\Xi_g)\to\EE F(\Xi)$ for every bounded vaguely continuous $F:\calN(E)\to\RR$. Equivalently, $\int f\,\dd\Xi_g$ converges in distribution to $\int f\,\dd\Xi$ for every nonnegative $f\in C_c(E)$.

For a locally finite measure $\Lambda$ on $E$, we write $\PPP(\Lambda)$ to mean a Poisson point process with intensity measure $\Lambda$. A point process $\Xi$ is Poisson with intensity $\Lambda$ if and only if for every finite collection of pairwise disjoint Borel sets $B_1,\ldots,B_m\subset E$ with $\Lambda(B_j)<\infty$, the random variables $\Xi(B_1),\ldots,\Xi(B_m)$ are independent Poisson random variables with means $\Lambda(B_1),\ldots,\Lambda(B_m)$ respectively.

Masur--Rafi--Randecker \cite{MRR25} showed that for $M$--bounded strata, among others, the rescaled lengths of short saddle connections joining distinct zeros converge in distribution to a Poisson point process. Fu and Sanchez~\cite{FS26} extended this result to holonomy vectors in the principal stratum. We discuss both results in \cref{subsec:mrr-poisson}. In this paper, we study a related geometric feature of a set of zeros that are close together. Let $\Sigma(X)$ be the set of zeros of $\omega$. A \emph{$q$--cluster} is a set $V$ of $q$ simple zeros. 

Rather than recording only the lengths of saddle connections joining the zeros of a cluster, we aim to record the local geometry around these zeros. To this end, our point process will be on the space of polynomial translation planes, defined as follows. For a holomorphic $1$--form $\omega$ on $\CC$, we call the pair $(\CC,\omega)$ a polynomial translation plane with $q$ simple zeros if $\omega=\dd P$ for a polynomial $P$ and $\omega$ has exactly $q$ zeros, all simple. The set of all polynomial translation planes with $q$ simple zeros, up to translation isomorphism, can be given a topology from period coordinates and Masur--Veech measure $\mu_q$, and we call this space $\calP_q$; more details are in \cref{def:plane-period-coordinates}. 

For this space, the analogue of bounded intervals is the following notion. For a plane $T=(\CC,\dd P)\in\calP_q$, let $\Sigma(T)$ be the set of zeros of $\dd P$, and define $\diam(T)$ to be the diameter of $\Sigma(T)$ measured in the flat metric $\abs*{\dd P}$. We say $A\subset \calP_q$ has \emph{bounded diameter} if there is a constant $B$ such that $\diam(T)<B$ for all $T\in A$.

In order to model the geometry of a cluster by a polynomial translation plane, we want to understand the geometry of a neighborhood of the cluster without interference from other zeros or the topology of the ambient surface. Let $\calV_q(X)$ be the collection of all $q$--clusters on $X$. For $V\in\calV_q(X)$, set $\rho=\diam(V)$. We call $V$ \emph{isolated} if its closed $\rho$--neighborhood $\overline{B_{\rho}(V)}\coloneqq \{x\in X:d(x,V)\leq \rho\}$ is an embedded topological disk and $\overline{B_{\rho}(V)}\cap\Sigma(X)=V$. Let $p(V)\in\calP_q$ be the polynomial translation plane model of an isolated $q$--cluster $V$ as in \cref{def:cluster-model}. 

Since the area of the surface is fixed while the number of simple zeros grows with the genus, we expect to find an increasing number of clusters below any fixed diameter bound. As in \cite{MRR25}, we need to choose a scale at which the number of small clusters remains of order one. As motivated in \cref{subsec:SV-method}, this scale is
\[
s_{q,g}=g^{-q/(2q-2)}.
\]
For $r>0$, let $D_r(\CC,\eta)=(\CC,r\eta)$. We define the \emph{rescaled cluster model} of an isolated $q$--cluster $V$ by $p_g(V)\coloneqq D_{1/s_{q,g}}p(V)$.

We record the isolated clusters in the rescaled point process on $\calP_q$ defined by
\[
\Xi_g\from \calH_{g} \to \calN(\calP_q), \qquad
\Xi_g(X)=\sum_{\substack{V\in\calV_{q}(X)\\ V\text{ isolated}}}\delta_{p_g(V)}.
\]
When $\calH_g(\kappa)$ is equipped with $\PP_g$, we consider $\Xi_g$ as a point process on $\calP_q$. For a Borel set $A\subset\calP_q$, we write $\Xi_g(A)$ for the random variable $X\mapsto\Xi_g(X)(A)$. Thus, $\Xi_g(A)$ counts the isolated $q$--clusters whose rescaled models belong to $A$.

We can now state our main result. Here $\bigotimes_{j=1}^m\operatorname{Poisson}(\lambda_j)$ is the law of a vector of independent Poisson random variables with means $\lambda_1,\ldots,\lambda_m$.

\begin{theorem}[Poisson process on polynomial translation planes]
	\label{thm:tree-Poisson}
	Fix $q\geq2$ and a finite collection of pairwise disjoint Borel sets $A_1,\ldots,A_m\subset\calP_q$ of bounded diameter. For every fixed $M>0$ and every sequence of $M$--bounded strata $\calH_g$, as $g\to\infty$,
	\[
	\bigl(\Xi_g(A_1),\ldots,\Xi_g(A_m)\bigr)
	\Longrightarrow\bigotimes_{j=1}^m\operatorname{Poisson}\bigl(4^q\mu_q(A_j)\bigr).
	\]
	In particular, 
	\[
	\Xi_g\Longrightarrow
	\PPP\bigl(4^q\mu_q\bigr).
	\]
	
	Moreover, for every fixed $L>0$ and with probability tending to one as $g\to\infty$, all $q$--clusters of diameter at most $Ls_{q,g}$ are isolated.
\end{theorem}
Thus, at every fixed rescaled diameter bound, $\Xi_g$ records all $q$--clusters with probability tending to one.

Since counts are integrals of indicator functions, which need not be continuous, convergence in distribution in $\calN(\calP_q)$ gives information about $\Xi_g(A)$ only by approximating $\mathbf{1}_A$ with functions in $C_c(\calP_q)$. The convergence $\Xi_g\Longrightarrow\PPP(4^q\mu_q)$ is equivalent to the joint Poisson convergence of counts for pairwise disjoint sets $A_j$ that are relatively compact and satisfy $\mu_q(\partial A_j)=0$. The first statement of \cref{thm:tree-Poisson} needs neither condition, so it is stronger than the statement of the vague convergence. For example, the set $\{T:\diam(T)\leq1\}$ is of bounded diameter but contains sequences of planes in which two zeros collide, and such sequences leave every compact subset of $\calP_q$. Moreover, the boundary of a Borel set of bounded diameter can have positive $\mu_q$--measure.

We are often interested in the shape of a cluster independently of its size. We define a \emph{configuration} as a scaling-invariant open subset $\calC\subset\calP_q$. We say that an isolated cluster $V$ has configuration $\calC$ if $p(V)\in\calC$, or equivalently, if $p_g(V)\in\calC$.

\begin{corollary}[Measurable statistics]\label{cor:measurable-statistics}
	Fix a configuration $\calC\subset\calP_q$, let $F$ be a locally compact, second-countable Hausdorff space, and let $f:\calC\to F$ be measurable. Suppose that $f^{-1}(K)$ has bounded diameter for every compact $K\subset F$. Then, as $g\to\infty$,
	\[
	f_*\bigl(\Xi_g|_{\calC}\bigr)\Longrightarrow\PPP(\nu_f),\qquad
	\nu_f=4^q f_*\bigl(\mu_q|_{\calC}\bigr).
	\]
	
	Moreover, for pairwise disjoint Borel sets $B_1,\ldots,B_m\subset F$ such that each $f^{-1}(B_j)$ has bounded diameter,
	\[
	\Bigl(f_*\bigl(\Xi_g|_{\calC}\bigr)(B_1),\ldots,f_*\bigl(\Xi_g|_{\calC}\bigr)(B_m)\Bigr)\Longrightarrow\bigotimes_{j=1}^m\operatorname{Poisson}\bigl(\nu_f(B_j)\bigr).
	\]
\end{corollary}

\Cref{cor:measurable-statistics} allows us to study several geometric quantities associated with a cluster, such as its diameter or the lengths of the edges of a shortest spanning tree. Here we focus on the total length of such a tree.

For $T=(\CC,\dd P)\in\calP_q$, let $\ell(T)$ denote the length of a shortest spanning tree whose vertices are the zeros of $T$ and whose edges are geodesic segments in the flat metric $\abs{\dd P}$. We define the length of an isolated cluster $V$ to be $\ell(p(V))$. Since $\ell$ is continuous and $\diam(T)\leq\ell(T)$, it satisfies the hypotheses of \cref{cor:measurable-statistics}. The point process recording the rescaled lengths of clusters of configuration $\calC$ is then
\[
\xi_{\calC,g}(X)\coloneqq \sum_{\substack{V\in\calV_q(X)\ \text{isolated}\\ p(V)\in\calC}}\delta_{\ell(p_g(V))}
=\ell_*\left(\Xi_g(X)|_{\calC}\right).
\]

\begin{corollary}[Cluster lengths]
	\label{thm:starcluster-Poisson}
	Fix $q\geq2$ and a configuration $\calC\subset\calP_q$. Then, as $g\to\infty$,
	\[
	\xi_{\calC,g}\Longrightarrow\PPP(\Lambda_\calC),\qquad \Lambda_\calC=4^q\,\ell_*(\mu_q|_{\calC}).\]
	
	The intensity measure satisfies $\Lambda_\calC([0,t])=c_\calC t^{2q-2}$ for every $t\geq0$, where
	\[
	c_\calC=4^q\mu_q\bigl(\calC\cap\{\ell\leq1\}\bigr).
	\] 
\end{corollary}

For $q=2$ and $\calC=\calP_2$, this recovers the main result of \cite{MRR25}; see \cref{subsec:mrr-poisson}. For $q=3$, we distinguish two configurations. Generically, the shortest spanning tree consists of two saddle connections meeting at a common zero. If one of the two angles between these saddle connections is less than $\pi$, we obtain a triangle configuration; if both angles are greater than $\pi$, we obtain a line configuration. We denote these configurations by $\cherry$ and $\midthreeline$, respectively; see \cref{calculations} for more details. We write $c_3$ for the constant $c_\calC$ with $\calC=\calP_3$.

In particular, by \cref{thm:starcluster-Poisson}, for every fixed $t>0$, the probability of finding an isolated $3$--cluster whose rescaled model has length at most $t$ satisfies
\[
\lim_{g\to\infty}
\PP_g\bigl(\xi_{\calP_3,g}([0,t])\geq1\bigr)
=1-e^{-c_3t^4}.
\]
The following theorem gives the explicit values of the intensity constants for $3$--clusters.

\begin{theorem}
	\label{thm:threecluster-Poisson}
	For $q=3$, the constants of \cref{thm:starcluster-Poisson} are as follows.
	\begin{align*}
		c_3 &= c_\cherry + c_\threeline\approx83.2319312276,\\
		c_\threeline &= 16\pi^2/3\approx52.6378901391,\\
		c_\cherry  &= \frac{8\pi}{9}\left(24+2\pi-7\sqrt{3}-\frac{20}{\sqrt{3}}\log\left(\frac{2+\sqrt{3}}{2}\right)\right) \approx 30.5940410885.
	\end{align*}
\end{theorem}

\subsection*{Outline of the proof}
We prove \cref{thm:tree-Poisson} with the axiomatic Poisson criterion of Rafi--Zorich (\cref{thm:axiomatic-poisson}), which reduces the problem to verifying axioms \textnormal{(A1)}--\textnormal{(A3)} for disjoint regions of bounded diameter. For \textnormal{(A1)}, in \cref{sec:collapsing-and-genericity} we define the bad set of geometrically non-generic surfaces and show that it has vanishing probability (\cref{thm:geometric-genericity}), using the Siegel--Veech estimates of \cref{subsec:SV-method} and the bound of Bowen--Rafi on the injectivity radius in \cref{subsec:injectivity-radius}. For \textnormal{(A2)}, on the remaining generic surfaces, all small clusters are isolated and pairwise disjoint (\cref{lem:cluster-disk-isolation}). For \textnormal{(A3)}, in \cref{sec:cluster-collapse} we collapse each isolated cluster to a single zero. This surgery is locally measure preserving in $\calH$ (\cref{prop:collapse-fiber-product}), and together with the volume asymptotics in~\eqref{eq:volume_stratum} it gives the limits of the factorial moments (\cref{thm:cluster-factorial-moments}). The proofs of the main results are assembled in \cref{subsec:main-proofs}, and \cref{calculations} computes the constants for $q=3$.

\subsection*{Acknowledgements}
We thank Kasra Rafi and Anja Randecker for their helpful discussions and guidance. The first author was supported by an NSERC Postgraduate Scholarship -- Doctoral, PGSD-600606-2025.

\section{Background}

\subsection{Translation surfaces, strata, and Masur--Veech measure}
\label{subsec:translation-surfaces}

Let $(X,\omega)$ be a translation surface, and recall that $\Sigma(X)$ is the set of zeros of $\omega$. Near any point $p\notin\Sigma(X)$, the primitive $z(x)=\int_p^x\omega$ is a local coordinate in which $\omega=\dd z$, and two such coordinates differ by a translation $z\mapsto z+c$. Pulling back the Euclidean metric $\abs{\dd z}$ therefore gives a well-defined flat metric $\abs{\omega}$ on $X\setminus\Sigma(X)$. The \emph{length} of a piecewise smooth path $\gamma$ is $\int_\gamma\abs{\omega}$, and for $x,y\in X$ we denote by $d(x,y)$ the infimum of the lengths of paths from $x$ to $y$. If the zeros have orders $m_1,\ldots,m_n$, then a zero of order $m_i$ has cone angle $2\pi(m_i+1)$, and $\sum_{i=1}^nm_i=2g-2$.

For a measurable set $A\subset X$, its flat area is
\[
\Area(A)
\coloneqq
\frac{i}{2}\int_A \omega\wedge\overline{\omega}=\int_A\dd x\wedge\dd y,
\]
where $z=x+iy$ is a local coordinate as above, so that $\frac{i}{2}\,\omega\wedge\overline{\omega}=\frac{i}{2}\,\dd z\wedge\mathrm{d}\bar z=\dd x\wedge\dd y$.

\begin{definition}[Naming]\label{def:naming}
	Let $(X,\omega)$ be a translation surface with $i_k$ zeros of order $a_k$ for $1\leq k\leq l$, where $a_1<\cdots<a_l$. A \emph{naming} of $(X,\omega)$ is a bijection
	\[
	f:\Sigma(X)\to\{(a_k,j):1\leq k\leq l,\ 1\leq j\leq i_k\}
	\]
	such that the first coordinate of $f(x)$ is the order of $x$. We call $f(x)$ the \emph{name} of $x$, and order names lexicographically: $(a,j)<(a',j')$ if $a<a'$, or if $a=a'$ and $j<j'$.
\end{definition}

For a fixed genus $g$ and a partition $2g-2=m_1+\cdots+m_n$, let $\calH_g(m_1,\ldots,m_n)$ denote the full stratum of translation surfaces of genus $g$ with zeros of orders $m_1,\ldots,m_n$ equipped with a naming. Two such surfaces are identified if there is a translation isomorphism preserving the names of the zeros. When the orders take the values $a_k$ with multiplicities $i_k$, we also write $\calH_g(a_1^{i_1},\ldots,a_l^{i_l})$. A stratum need not be connected; it has at most three connected components~\cite{KZ03}. We always work with the whole stratum, and $\PP_g$ is normalized on it. For the discussion of Masur--Veech measure below, write $\calH=\calH_g(m_1,\ldots,m_n)$ and let $\calH_1\subset\calH$ be the subset of unit-area surfaces. 

A \emph{saddle connection} on $(X,\omega)$ is a geodesic segment whose endpoints are zeros of $\omega$, possibly the same zero, and whose interior contains no zero. To an oriented saddle connection $\gamma$ on $(X,\omega)$, we associate its \emph{holonomy vector}
\[
\hol(\gamma)
\coloneqq
\int_\gamma\omega
\in\CC.
\]
Since a saddle connection is a straight segment in the local coordinates $z$, its length is $\abs*{\hol(\gamma)}$.

An oriented saddle connection defines a class in $H_1(X,\Sigma(X);\ZZ)$. Fix a basis $\calB$ of this group consisting of saddle connections. Identifying the relative homology of nearby surfaces with that of $(X,\omega)$, the \emph{period map}
\[
\mathrm{Per}\colon(X',\omega')\longmapsto\left(\int_\gamma\omega'\right)_{\gamma\in\calB}\in\CC^{2g+n-1}
\]
gives local coordinates on $\calH$, called \emph{period coordinates}, which make $\calH$ a complex orbifold of complex dimension $2g+n-1$~\cite{Zor06}.

Identify $\CC^{2g+n-1}$ with $\RR^{2(2g+n-1)}$ and let $\mathrm{Leb}$ be Lebesgue measure, normalized so that $[0,1]^{2(2g+n-1)}$ has volume $1$. Since $\calB$ is a $\ZZ$--basis, evaluating on $\calB$ identifies $H^1(X,\Sigma(X);\CC)$ with $\CC^{2g+n-1}$ and the integral lattice $H^1(X,\Sigma(X);\ZZ\oplus i\ZZ)$ with $(\ZZ\oplus i\ZZ)^{2g+n-1}$, which has covolume $1$. The Masur--Veech measure $\mu_{\mathrm{MV}}$ on the full stratum is defined on each chart by $\mu_{\mathrm{MV}}=\mathrm{Per}^*\mathrm{Leb}$. It does not depend on the choice of $\calB$: another basis differs by a matrix $G\in\mathrm{GL}(2g+n-1,\ZZ)$, which acts linearly over $\CC$ on $\CC^{2g+n-1}$ with real determinant $\abs{\det G}^2=1$. The measure $\mu_{\mathrm{MV}}$ is infinite. 

Let $d_{\calH}=\dim_{\RR}\calH=2(2g+n-1)$. For $r>0$, scaling the $1$--form, $(X,\omega)\mapsto(X,r\omega)$, multiplies all period coordinates by $r$ and the area by $r^2$. Hence, $\mu_{\mathrm{MV}}$ is homogeneous of degree $d_{\calH}$, and every surface in $\calH$ is obtained uniquely by scaling a surface in $\calH_1$. 

For a measurable set $V\subset\calH_1$, let $\Cone(V)=\{(X,r\omega):(X,\omega)\in V,\ 0<r\leq1\}$ and define
\[
\Vol(V)\coloneqq d_{\calH}\,\mu_{\mathrm{MV}}(\Cone(V)).
\]
This is a finite, $\SL(2,\RR)$--invariant measure on $\calH_1$~\cite{masur82,veech82}. By the homogeneity of $\mu_{\mathrm{MV}}$, we have the equivalent disintegration formula
\[
\dd\mu_{\mathrm{MV}}
=
r^{d_{\calH}-1}\,\dd r\,\dVol.
\]
Unless otherwise stated, $\calH_g(m_1,\ldots,m_n)$ denotes the unit-area stratum, as in the introduction. In particular, $\calH_g(1^{2g-2})$ denotes the unit-area principal stratum.

Using the algorithm of Eskin--Okounkov~\cite{EO01}, Eskin--Zorich~\cite{EZ15} predicted and Aggarwal~\cite[Theorem~1.4]{agg19} proved that
\begin{equation}
	\label{eq:volume_stratum}
	\Vol\bigl(\calH_g(m_1,\ldots,m_n)\bigr)
	=
	\frac{4}{\prod_{i=1}^n(m_i+1)}
	\left(
	1+\calO\left(\frac{1}{g}\right)
	\right).
\end{equation}
The implied constant in $\calO(1/g)$ is independent of the partition $(m_1,\ldots,m_n)$ of $2g-2$.

\subsection{The Siegel--Veech method}
\label{subsec:SV-method}

We recall the Siegel--Veech formula and the estimates for large genus used throughout the paper. We then use a volume heuristic to explain the scale at which $q$--clusters should be counted.

Let $\calH$ be a connected component of a stratum of unit-area translation surfaces. We will discuss \emph{Siegel--Veech configurations} $\calS$, which are distinct from the configurations of $q$--clusters defined in the introduction. A Siegel--Veech configuration specifies the orders of the endpoints of a collection of homologous saddle connections, whether the endpoints are distinct, and the multiplicity of the collection. The \emph{multiplicity} of a saddle connection $\gamma$ is the number of saddle connections homologous to $\gamma$, where two homologous loops bounding a common cylinder are counted only once \cite{EMZ03,Ran25}.

For $(X,\omega)\in\calH$, let $V_{\calS}(X,\omega)\subset\RR^2$ denote the set of holonomy vectors of collections in the Siegel--Veech configuration $\calS$. When $\calS$ has multiplicity greater than one, each collection of homologous saddle connections contributes a single holonomy vector.

Homologous saddle connections have the same holonomy, since $\hol(\gamma)$ depends only on the class of $\gamma$ in $H_1(X,\Sigma(X);\ZZ)$. Conversely, for $\mu_{\mathrm{MV}}$--almost every surface, saddle connections with the same holonomy are homologous: if $[\gamma_1]\neq[\gamma_2]$, then $\hol(\gamma_1)=\hol(\gamma_2)$ means that $\omega$ has period $0$ on the nonzero class $[\gamma_1]-[\gamma_2]$, which cuts out a proper linear subspace in period coordinates, and there are only countably many such classes.

For an integrable function $f\colon\RR^2\to\RR$ with compact support, its \emph{Siegel--Veech transform} is the function $\widehat f_{\calS}\colon\calH\to\RR$ defined by
\[
\widehat f_{\calS}(X,\omega)
\coloneqq
\sum_{v\in V_{\calS}(X,\omega)}f(v).
\]

\begin{theorem}[Siegel--Veech formula~\cite{Vee98}]
	\label{thm:SV-formula}
	For every Siegel--Veech configuration $\calS$, there exists a constant
	$c(\calS,\calH)$ such that
	\[
	\frac{1}{\Vol(\calH)}
	\int_{\calH}\widehat f_{\calS}\,\dVol
	=
	c(\calS,\calH)
	\int_{\RR^2}f(v)\,\dd v
	\]
	for every integrable function $f\colon\RR^2\to\RR$ with compact support.
\end{theorem}
The constant $c(\calS,\calH)$ is called the \emph{Siegel--Veech constant} of $\calS$ in $\calH$. In particular, if $f$ is the indicator function of the disk
\[
\DD(r)\coloneqq\{v\in\RR^2:\abs{v}\leq r\},
\]
then
\[
\frac{1}{\Vol(\calH)}
\int_{\calH}\widehat f_{\calS}\,\dVol
=
c(\calS,\calH)\pi r^2.
\]
Thus, the expected number of collections in the specified Siegel--Veech configuration of length at most $r$ is $c(\calS,\calH)\pi r^2$. In particular, this gives an upper bound on the probability of finding at least one such collection.

We now record the estimates needed later. From now on, as in the introduction, $\calH_g$ denotes an $M$--bounded stratum. Since it has simple zeros and, for large $g$, is neither hyperelliptic nor of even type, it is connected by the classification of Kontsevich--Zorich~\cite{KZ03}, so the estimates below concern the whole stratum. We suppress the stratum from the notation, although the Siegel--Veech constants depend on it. Since $M$ is fixed, there are only finitely many possible lists of non-simple zero orders. Thus, the estimates below are uniform over $M$--bounded strata, with implied constants depending on $M$ but not on $g$.

For saddle connections joining a fixed zero of order $m_1$ to a distinct fixed zero of order $m_2$, let $c_{m_1\singlesc m_2}$ denote the sum of the Siegel--Veech constants over all multiplicities. Note that the number of possible multiplicities depends only on $m_1$ and $m_2$. Then \cite[Theorem~10]{Ran25} gives
\begin{equation}
	\label{eq:SV-distinct-zeros}
	c_{m_1\singlesc m_2}
	=
	(m_1+1)(m_2+1)
	\left(1+\calO\left(\frac{1}{g}\right)\right)
	=\calO(1).
\end{equation}
For collections of homologous saddle connections joining distinct fixed zeros of orders $m_1$ and $m_2$, let $c_{m_1\homsc m_2}$ denote the sum of the Siegel--Veech constants over all multiplicities $p\geq2$. By \cite[Theorem~10]{Ran25},
\begin{equation}
	\label{eq:SV-homologous}
	c_{m_1\homsc m_2}
	=
	\calO\left(\frac{1}{g^2}\right).
\end{equation}
A saddle connection whose endpoints coincide is a \emph{loop} based at that zero. Finally, for loops of arbitrary multiplicity based at a fixed zero of order $m$, \cite[Corollary~7.4]{Ran25} gives
\begin{equation}
	\label{eq:SV-loops}
	c_{\anyloop m}
	=
	\frac{(m+1)^2}{2}
	\left(
	1+\calO\left(\frac{1}{g}\right)
	\right)
	=\calO(1).
\end{equation}
These estimates follow from the formulas of Eskin--Masur--Zorich~\cite{EMZ03}, together with the asymptotics for large genus established in~\cite{Ran25}; see also~\cite[Section~4]{MRR25}.

We finish with a heuristic, motivated by the principal-boundary method of Eskin--Masur--Zorich~\cite{EMZ03}, that predicts the scale at which $q$--clusters should be counted. Write $\calH_g=\calH_g(\beta,1^{n_g})$ and $\calH_g'=\calH_g(\beta,q,1^{n_g-q})$, where $n_g=2g-2-\abs{\beta}$ and $\abs{\beta}=\beta_1+\cdots+\beta_j$, and let $Z_s(X)$ be the number of $q$--clusters of diameter at most $s$ on $X\in\calH_g$,
\[
Z_s(X)=\sum_{V\in\calV_q(X)}\mathbf{1}_{\{\diam(V)\leq s\}}.
\] 
Heuristically, collapsing such a cluster produces a surface in $\calH_g'$, and its local geometry is recorded by $q-1$ relative periods, given by the holonomy vectors of shortest paths from a chosen zero to the remaining zeros of the cluster. Since the cluster has diameter at most $s$, these vectors have norm at most $s$, and we expect the corresponding region in period coordinates to have measure of order $s^{2q-2}$.

Summing over the $\binom{n_g}{q}$ choices of $q$ simple zeros and using~\eqref{eq:volume_stratum}, we expect
\[
\mathbb{E}[Z_s]
=\frac{1}{\Vol(\calH_g)}\int_{\calH_g}Z_s\,\dVol
\approx\binom{n_g}{q}\,\frac{\Vol(\calH_g')}{\Vol(\calH_g)}\,s^{2q-2}
\asymp g^q\,s^{2q-2}.
\]
This is of order one exactly at the scale
\[
s_{q,g}=g^{-q/(2q-2)}.
\]
For $q=2$, this gives the scale $g^{-1}$ found by Masur--Rafi--Randecker~\cite{MRR25} for saddle connections. The heuristic above is made precise in \cref{thm:cluster-factorial-moments}, where we compute the factorial moments of the cluster counts on the geometric generic set. Together with the fact that this set has probability tending to one, these estimates yield the Poisson limit in \cref{thm:tree-Poisson}.

\subsection{Poisson statistics for saddle connections}
\label{subsec:mrr-poisson}

We rephrase the result of \cite{MRR25} in terms of Poisson point processes.

Let $\mathrm{SC}(X)$ denote the set of unoriented saddle connections on $X$ joining distinct zeros.
Define 
\[\Xi_g^{\mathrm{SC}}\from \calH_g\to \calN([0,\infty)),\qquad \Xi_g^{\mathrm{SC}}(X)=\sum_{\gamma\in \mathrm{SC}(X)}\delta_{g\abs{\hol(\gamma)}}.\] 
Equivalently, for any Borel set $A\subset [0,\infty)$, \[\Xi_g^{\mathrm{SC}}(X)(A) = \#\{\gamma\in \mathrm{SC}(X): g\abs{\hol(\gamma)}\in A\}.\]
When $\calH_g$ is equipped with $\PP_g$, we consider $\Xi_g^{\mathrm{SC}}$ as a random counting measure. For a Borel set $A\subset[0,\infty)$, we write $\Xi_g^{\mathrm{SC}}(A)$ for the random variable $X\mapsto\Xi_g^{\mathrm{SC}}(X)(A)$.

Since both the number and the orders of the non-simple zeros are uniformly bounded in an $M$--bounded stratum, the hypotheses of \cite[Theorem~1.2]{MRR25} are satisfied. Thus, as $g\to\infty$, the point processes $\Xi_g^{\mathrm{SC}}$ converge in distribution, with respect to the vague topology, to $\PPP(\mu)$, where $\dd\mu(r)=16\pi r\,\dd r$. In particular, $\mu([a,b])=8\pi(b^2-a^2)$, which is the Poisson mean in the original formulation of Masur--Rafi--Randecker. Equivalently, for any $m$ pairwise disjoint bounded intervals $A_1,\dots,A_m\subset[0,\infty)$ and nonnegative integers $k_1,\dots,k_m$,
\[
\PP_g(\Xi_g^{\mathrm{SC}}(A_i)=k_i \text{ for all }i)\longrightarrow
\prod_{i=1}^m e^{-\mu(A_i)}\frac{\mu(A_i)^{k_i}}{k_i!}.
\]

For the principal stratum, Fu and Sanchez~\cite[Theorem~33]{FS26} refine this result by keeping track of the directions of saddle connections. Let $\Lambda^+(X)$ be the set of distinct holonomy vectors of saddle connections on $X$, with one representative of each pair $\{v,-v\}$ in
\[
H=\{(x,y)\in\RR^2:x>0\}\cup\{(0,y):y>0\}.
\]
They show that $\sum_{v\in\Lambda^+(X)}\delta_{gv}$ converges in distribution to a Poisson point process on $H$ with intensity $16\,\dd x\,\dd y$. They also prove joint convergence of the counts in arbitrary pairwise disjoint bounded Borel subsets of $H$. Taking lengths gives the intensity $16\pi r\,\dd r$ above.

This is the limiting process in \cref{thm:tree-Poisson} for $q=2$. A plane in $\calP_2$ is determined by the relative period between its two zeros up to sign. Choosing the representative in $H$ identifies $\mu_2$ with Lebesgue measure on $H$, and the factor $4^q$ becomes $16$.

\subsection{An estimate of the injectivity radius}
\label{subsec:injectivity-radius}

The following estimate of Bowen--Rafi controls the volume of the set $\calH_{\closedgeod}(B)$ of surfaces with a short closed geodesic (\cref{def:general-geometric-nongeneric}), which we exclude to ensure the existence of embedded disks around small clusters for our collapsing construction. Let $M>0$ and $\calH_g$ be any $M$--bounded stratum.

\begin{theorem}[Bowen--Rafi~\cite{BR26}]
	\label{thm:rafi-bowen}
	For every $\epsilon>0$, there exists $g_0=g_0(M,\epsilon)$ such that, for every
	$g>g_0$ and every $0<R<1$,
	\[
	\PP_g\left(
	\inj(X,\omega)\leq Rg^{-1/2}
	\right)
	<
	R^2g^\epsilon.
	\]
	Here $\inj(X,\omega)$ is the minimum, over all zeros
	$\sigma\in\Sigma(X)$, of half the length of the shortest
	nontrivial closed curve based at $\sigma$.
\end{theorem}

\subsection{An axiomatic Poisson criterion}
\label{subsec:axiomatic-poisson}

We use the following axiomatic Poisson criterion of Rafi--Zorich~\cite{RZ26}. The notation $\calN(E)$, its vague topology, $\PPP(\Lambda)$ and $\Longrightarrow$ are as in the introduction. 

Let $E$ be a locally compact, second-countable Hausdorff space and $\Lambda$ a locally finite Borel measure on $E$. A Borel set $I\subset E$ is a $\Lambda$--continuity set if $\Lambda(\partial I)=0$.

Let $(\Omega_g,\PP_g)$ be probability spaces indexed by $g\to\infty$. For $x\in\Omega_g$, let $\calY_g(x)$ be a finite or countable collection of objects, equipped with a symmetric relation whose related pairs are called disjoint. Each object $C$ has a mark $\tau_g(C)\in E$. In our application, $\Omega_g=\calH_g$, the objects are isolated $q$--clusters $V$ with marks $p_g(V)\in\calP_q$, and disjointness means having no zeros in common. Assume that
\[
\eta_{g}=\sum_{C\in\calY_{g}(x)}\delta_{\tau_{g}(C)}
\]
is a measurable random counting measure that is locally finite almost surely, and write $N_{g}(I)\coloneqq \eta_{g}(I)$ for its count in a Borel set $I\subset E$.

\begin{definition}[Counts of disjoint tuples]
	Fix pairwise disjoint Borel sets $I_1,\ldots,I_m\subset E$ with $\Lambda(I_j)<\infty$ and $N_{g}(I_j)<\infty$ almost surely, and a multi-index
	$\mathbf r=(r_1,\ldots,r_m)\in\NN_0^m$. Let
	\[
	J_{g,\mathbf r}(I_1,\ldots,I_m)
	\]
	be the number of tuples
	\[
	(C_{j,a})_{1\leq j\leq m,\;1\leq a\leq r_j}
	\]
	such that $\tau_{g}(C_{j,a})\in I_j$ for every $j,a$, and all
	objects appearing in the tuple are pairwise distinct and
	pairwise disjoint in the sense of the relation above. Thus $r_j$ entries are assigned to $I_j$, and these entries are ordered. We assume that these tuple counts are measurable.
\end{definition}

\begin{definition}[Geometric and moment hypotheses]
	\label{def:poisson-axioms}
	Fix a collection $\mathbf I=(I_1,\ldots,I_m)$ of pairwise disjoint Borel sets with $\Lambda(I_j)<\infty$ and $N_{g}(I_j)<\infty$ almost surely. The geometric and moment hypotheses for $\mathbf I$ are the existence of measurable sets
	\[
	\Bad_{g}(\mathbf I)\subset\Omega_{g},
	\qquad
	\Gen_{g}(\mathbf I)
	=
	\Omega_{g}\setminus\Bad_{g}(\mathbf I),
	\]
	satisfying the following axioms:
	\begin{enumerate}
		\item[\textnormal{(A1)}]
		$\PP_{g}\bigl(\Bad_{g}(\mathbf I)\bigr)\longrightarrow 0$.
		
		\item[\textnormal{(A2)}]
		If $x\in\Gen_{g}(\mathbf I)$, then any two distinct
		objects $C,C'\in\calY_{g}(x)$ with
		\[
		\tau_{g}(C),\tau_{g}(C')
		\in I_1\cup\cdots\cup I_m
		\]
		are disjoint.
		
		\item[\textnormal{(A3)}]
		For every $\mathbf r\in\NN_0^m$,
		\[
		\EE_{g}\!\left[
		J_{g,\mathbf r}(I_1,\ldots,I_m)
		\,\middle|\,
		\Gen_{g}(\mathbf I)
		\right]
		\longrightarrow
		\prod_{j=1}^m\Lambda(I_j)^{r_j}.
		\]
	\end{enumerate}
\end{definition}
Note that the generic set $\Gen_g(\mathbf I)$ may depend on the family $\mathbf I$, but not on the moment order $\mathbf r$.

By \textnormal{(A1)}, $\PP_g(\Gen_g(\mathbf I))\to1$, so the conditional expectations in \textnormal{(A3)} are well defined for all sufficiently large $g$. The advantage of working with these conditional moments is that we do not need moment estimates on the non-generic set.

\begin{theorem}[Axiomatic Poisson limit]
	\label{thm:axiomatic-poisson}
	Let $I_1,\ldots,I_m$ be pairwise disjoint Borel subsets of $E$ with $\Lambda(I_j)<\infty$ and $N_{g}(I_j)<\infty$ almost surely. If \textnormal{(A1)}--\textnormal{(A3)} of \cref{def:poisson-axioms} hold for this family, then for every $k_1,\ldots,k_m\in\NN_0$,
	\[
	\PP_{g}\!\left(
	N_{g}(I_1)=k_1,\ldots,N_{g}(I_m)=k_m
	\right)
	\longrightarrow
	\prod_{j=1}^m
	e^{-\Lambda(I_j)}
	\frac{\Lambda(I_j)^{k_j}}{k_j!}.
	\]
	If \textnormal{(A1)}--\textnormal{(A3)} hold for every finite family of pairwise disjoint relatively compact open $\Lambda$--continuity sets, then
	\[
	\eta_{g}\Longrightarrow\PPP(\Lambda)
	\]
	in the vague topology on $\calN(E)$, and the joint count limit above holds for all pairwise disjoint relatively compact $\Lambda$--continuity sets.
\end{theorem}

\section{Geometric genericity}
\label{sec:collapsing-and-genericity}
We now define the geometric generic sets that will be used in the collapsing construction. \cref{thm:geometric-genericity} gives that the non-generic set has asymptotically negligible volume. We will then show that all sufficiently small $q$--clusters on generic surfaces are isolated. Together with \cref{thm:geometric-genericity}, this proves the final assertion of \cref{thm:tree-Poisson}.

\subsection{Geometric generic sets in general strata}
\label{subsec:geometric-generic-sets}

Fix an integer $q\geq2$ and $M>0$. 

For each $g$, let $\calH$ be an $M$--bounded stratum, let $\beta$ list its non-simple zero orders, and set $n_g\coloneqq2g-2-\abs{\beta}$. Here $\abs{\beta}<M$ by assumption, and we write $\calH\coloneqq\calH_g(\beta,1^{n_g})$.
The case $\beta=\varnothing$ gives the principal stratum. The partition $\beta$ may vary with $g$. Since only finitely many partitions $\beta$ satisfy $\abs{\beta}<M$, the implied constants in the estimates below can be chosen independently of $g$ and $\beta$.

A \emph{closed geodesic} on $(X,\omega)$ is a closed curve that is straight away from the zeros and, at each zero it passes through, makes angle at least $\pi$ on both sides. It is either the core curve of a flat cylinder, avoiding the zeros, or a closed chain of saddle connections; we say \emph{possibly through zeros} to include the latter. A loop is a closed geodesic only if it makes angle at least $\pi$ on both sides at its base point, so a short loop and a short closed geodesic are different conditions.

Fix $B>0$. We define the following geometric non-generic subsets of $\calH$.

\pagebreak[3]
\begin{definition}
	\label{def:general-geometric-nongeneric}
	\allowdisplaybreaks[4]
	Let
	\begin{align*}
		\calH_{\anyloop 1}(B)
		&\coloneqq
		\left\{
		\begin{aligned}
			(X,\omega)\in\calH:\;&
			\text{$(X,\omega)$ contains a loop of length at most $Bs_{q,g}$}\\
			&\text{based at a simple zero}
		\end{aligned}
		\right\},\\[1ex]
		\calH_{\anyloop *}(B)
		&\coloneqq
		\left\{
		\begin{aligned}
			(X,\omega)\in\calH:\;&
			\text{$(X,\omega)$ contains a loop of length at most $Bs_{q,g}$}\\
			&\text{based at a non-simple zero}
		\end{aligned}
		\right\},\\[1ex]
		\calH_{*\singlesc *}(B)
		&\coloneqq
		\left\{
		\begin{aligned}
			(X,\omega)\in\calH:\;&
			\text{there is a saddle connection of length at most $Bs_{q,g}$}\\
			&\text{joining a non-simple zero to another zero}
		\end{aligned}
		\right\},\\[1ex]
		\calH_{\closedgeod}(B)
		&\coloneqq
		\left\{
		\begin{aligned}
			(X,\omega)\in\calH:\;&
			\text{$(X,\omega)$ contains a closed geodesic, possibly through zeros,}\\
			&\text{of length at most $Bs_{q,g}$}
		\end{aligned}
		\right\},\\[1ex]
		\calH_{>q}(B)
		&\coloneqq
		\left\{
		\begin{aligned}
			(X,\omega)\in\calH:\;&
			\text{$(X,\omega)$ contains a set of $q+1$ simple zeros}\\
			&\text{with diameter at most $Bs_{q,g}$}
		\end{aligned}
		\right\}.
	\end{align*}
	The \emph{geometric non-generic subset} of $\calH$ is
	\[
	\calH_{\mathrm{NG}}(B) \coloneqq \calH_{\anyloop 1}(B) \cup \calH_{\anyloop *}(B) \cup \calH_{*\singlesc *}(B) \cup \calH_{\closedgeod}(B) \cup \calH_{>q}(B), \]
	and the \emph{geometric generic subset} is
	$\calH_{\Gen}(B) \coloneqq \calH\setminus\calH_{\mathrm{NG}}(B)$. We suppress $B$ from the notation when it is fixed.
\end{definition}

\begin{theorem}[The non-generic set has negligible volume]
	\label{thm:geometric-genericity}
	For fixed $q\geq2$, $M>0$ and $B>0$, and every sequence of $M$--bounded strata $\calH=\calH_g(\beta,1^{n_g})$, we have
	\[
	\PP_g\bigl(\calH\setminus\calH_{\Gen}(B)\bigr)
	=\frac{\Vol(\calH_{\mathrm{NG}}(B))}{\Vol(\calH)}\longrightarrow0,
	\qquad
	\frac{\Vol(\calH_{\Gen}(B))}{\Vol(\calH)}\longrightarrow1
	\quad\text{as }g\longrightarrow\infty.
	\]
\end{theorem}

\begin{proof}
	We follow the decomposition used in \cite[Propositions~6.2 and~6.4]{MRR25}. Write $s=s_{q,g}$. The sets $\calH_{\anyloop 1}, \calH_{\anyloop *}, \calH_{*\singlesc *}$ are estimated by the Siegel--Veech formula and \cref{eq:SV-loops,eq:SV-distinct-zeros}. There are $n_g=O(g)$ choices of a simple zero and a bounded number of non-simple zeros, whose orders are bounded in terms of $M$. Consequently,
	\[
	\frac{\Vol\bigl(\calH_{\anyloop 1}\cup\calH_{\anyloop *}
		\cup\calH_{*\singlesc *}\bigr)}{\Vol(\calH)}
	=O(gs^2)+O(s^2)+O(gs^2)=O(gs^2)
	=O(g^{-1/(q-1)}).
	\]
	
	For $\calH_{\closedgeod}$, consider a closed geodesic of length at most $Bs$. If it passes through a zero, it is already a nontrivial closed curve based at a zero. Otherwise, it lies in a maximal flat cylinder, and either boundary component of this cylinder gives a closed curve of the same length passing through a zero. Hence $\inj(X,\omega)\leq Bs/2$ on $\calH_{\closedgeod}(B)$. Fix $0<\epsilon<1/(q-1)$. Applying \cref{thm:rafi-bowen} with $R_g=(B/2)\sqrt g\,s$ gives, for all sufficiently large $g$, \[ \frac{\Vol(\calH_{\closedgeod}(B))}{\Vol(\calH)} \leq \PP_g\!\left(\inj(X,\omega)\leq \frac{Bs}{2}\right) < \frac{B^2}{4}\,g^{-1/(q-1)+\epsilon}\longrightarrow0. \] 
	
	Now suppose $(X,\omega)\in\calH_{>q}(B)$. We bound the volume of this locus by collapsing zeros of such a set into a single zero, one at a time, which maps the surface into strata with fewer simple zeros. By definition, the surface contains at least one set $\calZ$ of $q+1$ simple zeros of diameter at most $Bs$. Fix a naming of $(X,\omega)$ (\cref{def:naming}). Among these sets, choose the one whose names, listed in increasing order, are lexicographically smallest, and let $z\in\calZ$ be its zero with the smallest name. We call $z$ the \emph{distinguished zero}. We then repeat the following step at most $q$ times. 
	
	Let $w$ be the zero nearest to $z$, taking the one with the smallest name in case of ties, and let $\gamma$ be a shortest saddle connection from $z$ to $w$. If $w$ is simple, $\gamma$ has multiplicity one, and its ghost double is embedded, disjoint from $\gamma$ except at $w$, and contains no zero other than $w$, we collapse $w$ into $z$ as follows.
	
	We use the construction of~\cite[Section~5]{MRR25}. The \emph{ghost double} of $\gamma$ is the geodesic segment $\gamma'$ of length $\abs{\gamma}$ that starts at $w$ on the separatrix making angle $2\pi$ with $\gamma$. This separatrix is unique when $w$ is simple. Cut the surface along $\gamma$ and $\gamma'$, and glue each side of the slit along $\gamma$ to the corresponding side of the slit along $\gamma'$. In the resulting surface the two copies of $w$ are regular points and $z$ is a zero of order one higher. Conversely, a zero of order $k+1$ is split into zeros of orders $k$ and $1$, joined by a saddle connection with a prescribed holonomy vector, by choosing two adjacent geodesic segments leaving the zero with that holonomy, that is, two such segments separated by angle $2\pi$, and reversing the cut and glue. With the $2\pi$ sector on a fixed side, this can be done in $k+2$ ways.
	
	We claim that collapsing $w$ into $z$ does not increase the distance from any remaining zero $u$ to the distinguished zero. Let $\delta=d(z,w)$ and consider a shortest path from $z$ to $u$. If this path meets one of the slits, let $p$ be its last intersection with the slits, at distance $t$ along the slit from $w$. By the triangle inequality, $d(z,p)\geq\delta-t$. After the surgery, the corresponding point of the glued slit can be reached from the distinguished zero by a path of length $\delta-t$. Following the remaining part of the original path gives a path to $u$ of no greater length. Hence after $i$ collapses, at least $q-i$ of the zeros of $\calZ$ are still within distance $Bs$ of $z$, and the surface lies in
	\[
	\calH_g^{(i)}\coloneqq\calH_g(\beta,i+1,1^{n_g-i-1}),\qquad 0\leq i\leq q,
	\]
	where $z$ is the distinguished zero of order $i+1$. After each collapse, we assign $z$ the largest name among the zeros of its order, preserving the relative order of the names of the remaining zeros. We also do this for $i=0$, after selecting $z$ and recording its original name. In particular, while $i<q$, the saddle connection $\gamma$ has length at most $Bs$.
	
	If one of the conditions for collapsing fails after $i<q$ collapses, we stop. Outside a set of measure zero, the current surface already lies in one of the following sets, so on this part the map is the composition of the $i$ collapses with the inclusion into that set. Let $\calH^{g,i}_{z\singlesc *}\subset\calH_g^{(i)}$ be the set of surfaces with a saddle connection of length at most $Bs$ from the distinguished zero to a different non-simple zero, let $\calH^{g,i}_{z\homsc 1}\subset\calH_g^{(i)}$ be the set of surfaces with a pair of homologous saddle connections of length at most $Bs$ from the distinguished zero to a simple zero, and write $\calE_i$ for their union. If $w$ is non-simple, the surface lies in $\calH^{g,i}_{z\singlesc *}$, and if $\gamma$ has multiplicity greater than one, it lies in $\calH^{g,i}_{z\homsc 1}$. 
	
	It remains to consider the case in which the ghost double cannot be constructed as required. Since $\gamma$ and $\gamma'$ have the same direction, an intersection away from their common starting point, or a self-intersection of $\gamma'$, forces a return to a zero. Thus the ghost double contains a saddle connection starting at $w$, parallel to $\gamma$, and of length at most $\abs{\gamma}$. If these saddle connections are not homologous, their being parallel is a condition of real codimension one in period coordinates. If they are homologous, they have the same length and endpoints, so $\gamma$ has multiplicity greater than one and the surface lies in $\calH^{g,i}_{z\homsc 1}$. See also the proof of Proposition~6.2 in \cite{MRR25}.
	
	The stratum $\calH_g^{(i)}$ is $(M+q)$--bounded and the distinguished zero has order at most $q$, so the estimates of \cref{subsec:SV-method} apply to it. There are only boundedly many non-simple zeros, so \cref{eq:SV-distinct-zeros} gives the first estimate below. For the second, \cref{eq:SV-homologous} gives $O(g^{-2})$ for each fixed endpoint, and there are $O(g)$ possible simple endpoints. The Siegel--Veech formula therefore gives
	\[
	\frac{\Vol(\calH^{g,i}_{z\singlesc *})}{\Vol(\calH_g^{(i)})}=O(s^2),\qquad
	\frac{\Vol(\calH^{g,i}_{z\homsc 1})}{\Vol(\calH_g^{(i)})}=O(s^2/g).
	\]
	
	With $\DD(r)$ as in \cref{subsec:SV-method}, identifying $\RR^2$ with $\CC$, set
	\[
	\DD^i(r)\coloneqq\underbrace{\DD(r)\times\cdots\times\DD(r)}_{i\text{ times}},
	\]
	with $\DD^0(r)$ a singleton. By recording the holonomy vectors in the order in which the saddle connections are collapsed, we obtain a map from $\calH_{>q}(B)$, outside a set of measure zero, into
	\[
	\bigl(\calH_g^{(q)}\times\mathcal M\times\DD^q(Bs)\bigr)
	\sqcup\bigsqcup_{i=0}^{q-1}\bigl(\calE_i\times\mathcal M_i\times\DD^i(Bs)\bigr).
	\]
	
	As in \cite[Section~5]{MRR25}, each collapse is locally measure preserving, and hence so is the above map. In particular, the inverse images of the measure-zero exceptional sets encountered at intermediate stages also have measure zero.
	
	The finite sets $\mathcal M$ and $\mathcal M_i$ record the names and the choices needed to reverse the surgery. To reconstruct a surface from its image, each holonomy vector determines a direction at the distinguished zero, and we must choose two adjacent segments leaving the distinguished zero with that holonomy. The distinguished zero has order at most $q+1$, so there are at most $q+2$ such segments, and hence at most $q+2$ choices of adjacent pairs at each reverse step. We also record the original name of the distinguished zero, followed by the original names of the simple zeros in the order in which they were collapsed. There are $i+1$ such names for a surface sent to $\calE_i$ after $i$ collapses, and $q+1$ for a surface on which all $q$ collapses succeed. Since $q$ is fixed, we obtain $\#\mathcal M_i=O(g^{i+1})$ and $\#\mathcal M=O(g^{q+1})$. Thus the above map is finite-to-one.
	
	The asymptotics~\eqref{eq:volume_stratum} give
	\[
	\frac{\Vol(\calH_g^{(q)})}{\Vol(\calH)}
	=\frac{2^{q+1}}{q+2}\bigl(1+O(g^{-1})\bigr).
	\]
	Similarly, for every $0\leq i<q$, the ratio of stratum volumes $\Vol(\calH_g^{(i)})/\Vol(\calH)$ is $O(1)$. Thus, for some constant $C$ depending only on $q,M,B$,
	\begin{align*}
		\frac{\Vol(\calH_{>q}(B))}{\Vol(\calH)}
		&\leq Cg^{q+1}\frac{\Vol(\calH_g^{(q)})}{\Vol(\calH)}s^{2q}
		+C\sum_{i=0}^{q-1}g^{i+1}s^{2i}\left(s^2+\frac{s^2}{g}\right)\\
		&=O(g^{q+1}s^{2q})
		+O\left(\sum_{i=0}^{q-1}(gs^2)^{i+1}\right)\\
		&=O(g^{q+1}s^{2q})+O(gs^2)\\
		&=O\bigl(g^{-1/(q-1)}\bigr)\longrightarrow0,
	\end{align*}
	where in the penultimate equality we used that $gs^2=g^{-1/(q-1)}\to0$ and $q$ is fixed.
	
\end{proof}

\subsection{Isolation of small clusters}

Fix $q\geq2$, $M>0$, and $L>0$. Let $\calH=\calH_g(\beta,1^{n_g})$ be an $M$--bounded stratum and write $s=s_{q,g}$. We use the geometric generic set $\calH_{\Gen}(B)$ from \cref{def:general-geometric-nongeneric}, with $B=10L$. We will show that every $q$--cluster $V$ with $\diam(V)\leq Ls$ on a surface in this generic set is isolated. Since the generic set has probability tending to one, this will give the required probability statement.

\begin{lemma}[Local model of a metric ball]
	\label{lem:local-disk-model}
	Let $(X,\omega)$ be a translation surface, let $z$ be a simple zero, and let $\rho>0$. Suppose that every zero in $\overline{B_\rho(z)}$ is simple, that $\partial B_\rho(z)$ contains no zeros, and that $X$ contains no closed geodesic, possibly through zeros, of length at most $2\rho$. Then $\overline{B_\rho(z)}$ is an embedded topological disk.
	
	More generally, suppose that $A$ is a nonempty finite set of zeros and that $D=\overline{B_\rho(A)}$ is an embedded topological disk whose boundary contains no zeros. Under a developing map $F$ of $D$, its boundary consists of positively oriented circular arcs centered at $F(c)$, of radius $\rho-d(c,A)$, where $c$ ranges over the zeros in $D$.
\end{lemma}

\begin{proof}
	Since all cone angles of a translation surface are at least $2\pi$, its universal cover $\widetilde X$, equipped with the lifted flat metric, is CAT(0). Let $\widetilde z$ be a lift of $z$. The covering projection is injective on $\overline{B_\rho(\widetilde z)}$. Otherwise, a geodesic joining two distinct points with the same projection would project to a noncontractible closed curve of length at most $2\rho$. Its free homotopy class would contain a closed geodesic of at most this length, contradicting the assumption.
	
	Since every shortest path starting at $z$ lifts to a path starting at $\widetilde z$, the covering projection maps $\overline{B_\rho(\widetilde z)}$ onto $\overline{B_\rho(z)}$. By injectivity, we may therefore identify these two balls. In particular, its lift is convex, so $\overline{B_\rho(z)}$ is contractible. Since its boundary contains no zeros, every boundary point has a Euclidean coordinate neighborhood in which the ball is a convex planar region with nonempty interior. Thus every boundary point has a half-disk neighborhood. Consequently, the ball is a compact contractible surface with boundary, hence a topological disk.
	
	For the more general statement, let $x\in\partial D$ and consider a shortest path from $A$ to $x$, which has length $\rho$. Let $c$ be the last zero along this path, possibly its starting point. Since the path is shortest, its portion from $A$ to $c$ has length $d(c,A)$. The remaining portion develops into a straight segment of length $\rho-d(c,A)$. Hence
	\[
	\abs{F(x)-F(c)}=\rho-d(c,A).
	\]
	Since there are finitely many zeros in $D$, the developed boundary lies in a finite union of circles. Distinct circles intersect at finitely many points, and $F$ is locally injective along the boundary, so the developed boundary consists of finitely many circular arcs. Moreover, the final straight segment approaches the boundary radially from the interior of $D$, so the arcs are positively oriented.
\end{proof}

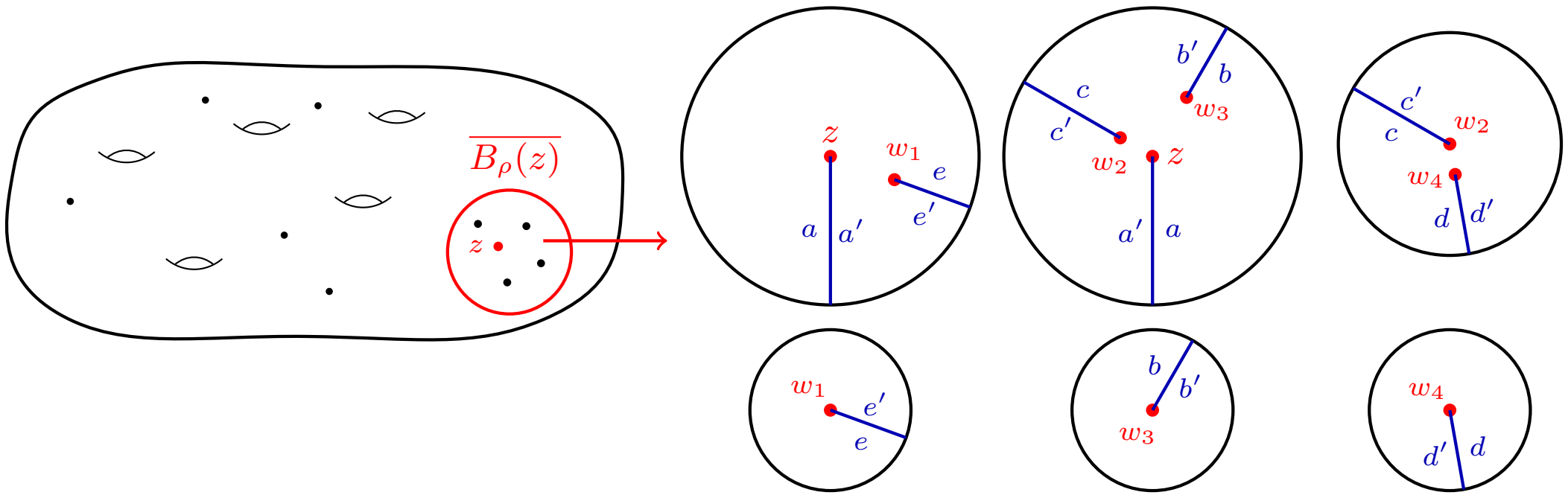
\begin{figure}[htbp]
	\centering
	\begin{tikzpicture}[scale=1]
		\def\slit#1#2#3#4#5#6{%
			\draw[blue!70!black,thick] ($#1+(#2:#3)$) -- ($#1+(#2:#4)$);
			\path ($#1+(#2:{(#3+#4)/2})$) ++({#2+90}:0.17) node[font=\scriptsize,blue!70!black] {$#5$};
			\path ($#1+(#2:{(#3+#4)/2})$) ++({#2-90}:0.17) node[font=\scriptsize,blue!70!black] {$#6$};}
		\def\zr#1#2#3#4#5{\fill[red] ($#1+(#2:#3)$) circle (1.5pt); \path ($#1+(#2:#3)$) ++(#5:0.24) node[red,font=\scriptsize] {$#4$};}
		\def\ctr#1#2#3{\fill[red] #1 circle (1.5pt); \path #1 ++(#2:0.24) node[red,font=\scriptsize] {$#3$};}
		\begin{scope}[scale=1]
			\draw[thick] plot[smooth cycle,tension=0.8] coordinates {(-2.6,0.4) (-1.8,1.2) (0,1.3) (2.2,1.1) (2.8,0.1) (2.1,-0.95) (0,-1.1) (-2.2,-0.9)};
			\foreach \x/\y in {-1.6/0.5,-0.4/0.75,-1.0/-0.45,0.5/0.1,0.8/0.85}{
				\begin{scope}[shift={(\x,\y)}]
					\draw (-0.25,0.04) to[bend right=40] (0.25,0.04);
					\draw (-0.17,-0.01) to[bend left=40] (0.17,-0.01);
			\end{scope}}
			\foreach \x/\y in {-2.1/0.1,-0.9/1.0,0.2/-0.7,0.1/0.95,-0.2/-0.2} \fill (\x,\y) circle (0.9pt);
			\draw[red,thick] (1.8,-0.35) circle (0.55);
			\node[red,font=\small] at (1.85,0.5) {$\overline{B_\rho(z)}$};
			\fill[red] (1.7,-0.3) circle (1.2pt) node[left,font=\scriptsize] {$z$};
			\foreach \x/\y in {1.95/-0.12,2.08/-0.45,1.78/-0.62,1.52/-0.1} \fill (\x,\y) circle (1pt);
		\end{scope}
		\draw[->,red,thick] (2.1,-0.25) -- (3.2,-0.25);
		\begin{scope}[shift={(4.65,0.5)},scale=1.1]
			\draw[thick] (0,0) circle (1.2);
			\fill[red] (0,0) circle (1.5pt) node[above,font=\small,red] {$z$};
			\slit{(0,0)}{-90}{0}{1.2}{a'}{a}
			\zr{(0,0)}{-20}{0.55}{w_1}{70}
			\slit{(0,0)}{-20}{0.55}{1.2}{e}{e'}
			\draw[thick] (2.6,0) circle (1.2);
			\fill[red] (2.6,0) circle (1.5pt) node[right,font=\small,red] {$z$};
			\slit{(2.6,0)}{-90}{0}{1.2}{a}{a'}
			\zr{(2.6,0)}{150}{0.3}{w_2}{250}
			\slit{(2.6,0)}{150}{0.3}{1.2}{c'}{c}
			\zr{(2.6,0)}{60}{0.55}{w_3}{-30}
			\slit{(2.6,0)}{60}{0.55}{1.2}{b'}{b}
			\draw[thick] (2.6,-2.05) circle (0.65);
			\ctr{(2.6,-2.05)}{240}{w_3}
			\slit{(2.6,-2.05)}{60}{0}{0.65}{b}{b'}
			\draw[thick] (5.0,0.1) circle (0.9);
			\ctr{(5.0,0.1)}{40}{w_2}
			\slit{(5.0,0.1)}{150}{0}{0.9}{c}{c'}
			\zr{(5.0,0.1)}{-80}{0.25}{w_4}{190}
			\slit{(5.0,0.1)}{-80}{0.25}{0.9}{d'}{d}
			\draw[thick] (5.0,-2.05) circle (0.65);
			\ctr{(5.0,-2.05)}{140}{w_4}
			\slit{(5.0,-2.05)}{-80}{0}{0.65}{d}{d'}
			\draw[thick] (0,-2.05) circle (0.65);
			\ctr{(0,-2.05)}{135}{w_1}
			\slit{(0,-2.05)}{-20}{0}{0.65}{e'}{e}
		\end{scope}
	\end{tikzpicture}
	\caption{Left: the ball $\overline{B_\rho(z)}$ about a simple zero $z$, containing four other simple zeros $w_1,\dots,w_4$. Right: its local model. The two large disks have radius $\rho$ and are centered at $z$, and the disk centered at each other zero $w_i$ has radius $\rho-d(z,w_i)$. Each slit is glued to the slit with the same letter, with the side labelled $x$ glued to the side labelled $x$ and the side labelled $x'$ to the side labelled $x'$.}
	\label{fig:disk-model}
\end{figure}

The local geometry can be visualized by gluing Euclidean disks along slits, as in \cref{fig:disk-model}. The cone angle $4\pi$ at $z$ gives two disks of radius $\rho$. When a shortest path reaches another simple zero $w_i$, the sector of possible geodesic continuations has angle $4\pi-2\pi=2\pi$, giving an additional disk of radius $\rho-d(z,w_i)$.

\begin{lemma}[Isolation and disjoint neighborhoods]
	\label{lem:cluster-disk-isolation}
	Let $B=10L$ and $(X,\omega)\in\calH_{\Gen}(B)$, and let $V$ be a $q$--cluster on $X$ with $\diam(V)\leq Ls$.
	Then $V$ is isolated, and for every $z\in V$ and every $t$ with $\max_{v\in V}d(z,v)<t\leq 3Ls$, the closed ball $\overline{B_t(z)}$ is an embedded topological disk whose zeros are exactly $V$. These neighborhoods are disjoint for distinct clusters. In particular, distinct $q$--clusters of diameter at most $Ls$ have no zeros in common.
\end{lemma}

\begin{proof}
	Write $r=Ls$, so that $\diam(V)\leq r$ and $Bs=10r$. If a zero outside $V$ lay within distance $3r$ of $V$, the closest such zero would be joined to $V$ by a saddle connection of length at most $3r$, putting the surface in $\calH_{*\singlesc *}(B)$ if the zero is non-simple, and in $\calH_{>q}(B)$ if it is simple, since together with $V$ it would give $q+1$ simple zeros of diameter at most $4r$. There is also no closed geodesic of length at most $6r$, since $6r<Bs$ and $(X,\omega)\notin\calH_{\closedgeod}(B)$. 
	Hence, for every $z\in V$ and every $t$ with $\max_{v\in V}d(z,v)<t\leq 3r$, the ball $\overline{B_t(z)}$ satisfies the hypotheses of \cref{lem:local-disk-model}, since all zeros in $V$ lie in its interior and there are no other zeros in the ball. This gives the statement about the balls $\overline{B_t(z)}$.
	The neighborhood $\overline{B_{\diam(V)}(V)}$ is a union of balls of radius $\diam(V)$ about the points of $V$, each containing $z$ and contained in the disk $\overline{B_{3r}(z)}$, in which balls are convex. So it contains the geodesic segment from $z$ to each of its points. Hence, it is a disk and its zeros are exactly $V$. Thus $V$ is isolated. Finally, if neighborhoods centered at $z\in V$ and $z'\in V'$ belonging to distinct clusters intersect, then $d(z,z')\leq 6r$. Since both clusters have diameter at most $r$, the triangle inequality gives
	\[
	\diam(V\cup V')\leq r+6r+r=8r.
	\]
	As $V$ and $V'$ are distinct, their union contains at least $q+1$ simple zeros, putting the surface in $\calH_{>q}(B)$, a contradiction.
\end{proof}

Consequently, for every fixed $L>0$,
\[
\PP_g\!\left(\exists V\in\calV_{q}(X):\ \diam(V)\leq Ls_{q,g},\
V\text{ is not isolated}\right)
\leq\frac{\Vol(\calH_{\mathrm{NG}}(B))}{\Vol(\calH)}
\longrightarrow0
\]
by \cref{thm:geometric-genericity}. This proves the final assertion of \cref{thm:tree-Poisson}.

\section{Collapsing a cluster}
\label{sec:cluster-collapse}

We now turn to the collapsing construction. In this section we introduce the tools that let us replace each isolated $q$--cluster by a single zero of order $q$, while its original local geometry is recorded by a translation plane in $\calP_q$.

Recall that a \emph{polynomial translation plane} is a pair $(\CC,\eta)$, where $\eta=\dd P$ for a nonconstant polynomial $P$. All translation planes considered below are polynomial. Two such planes $(\CC,\eta)$ and $(\CC,\eta')$ are \emph{translation equivalent}, or \emph{isomorphic}, if there is a biholomorphism $f:\CC\to\CC$ such that $f^*\eta'=\eta$.

A \emph{rooted polynomial translation plane} is a polynomial translation plane with a distinguished zero, called its root. Isomorphisms for rooted translation planes must preserve the root. By translating the coordinate, we may represent every rooted translation plane with one whose root is at $0$.

A \emph{translation surface with boundary} is a pair $(X,\omega)$, where $X$ is a compact connected topological surface with boundary embedded in a Riemann surface, and $\omega$ is a holomorphic $1$--form on a neighborhood of $X$, nonvanishing on $\partial X$. A \emph{translation disk} is such a surface $(D,\eta)$ homeomorphic to the closed disk. When a positively oriented boundary parametrization $\gamma:S^1\to\partial D$ is specified, we write $(D,\eta,\gamma)$.

A \emph{developing map} on a connected region $U$ is a primitive $F:U\to\CC$ of $\omega$. When it exists, it is unique up to an additive constant. Fixing $p\in U$ and requiring $F(p)=0$ gives the \emph{centered developing map around $p$},
\[
F(x)=\int_p^x\omega,
\]
where the integral is taken along any path in $U$. For $p\notin\Sigma(X)$ this is the local coordinate $z$ of \cref{subsec:translation-surfaces}. If $p$ is a zero of order $m$, then near $p$ the map $F$ has a holomorphic $(m+1)$th root $h$, which is a local coordinate in which $\omega=\dd(h^{m+1})$. Every translation disk admits a global developing map because it is simply connected.

Suppose that $F=x+iy$ is a developing map on a compact region $U\subset X$ with piecewise smooth boundary. Since $\omega=\dd F=\dd x+i\dd y$, the flat area form on $U$ is $\dd x\wedge\dd y$. Hence, by Stokes' theorem,
\[
\Area(U)=\int_U\dd x\wedge\dd y=\frac12\int_{\partial U}(x\dd y-y\dd x).
\]
Thus, whenever a global developing map exists, the area of a region can be recovered from its developed boundary.

A closed curve $\beta:S^1\to\CC\setminus\{0\}$ is \emph{star shaped} if its argument is strictly increasing, that is, if a continuous lift of $\arg\beta$ is strictly increasing. For piecewise smooth $\beta$, writing $\beta=re^{i\theta}$, we have $\operatorname{Im}(\overline{\beta}\beta')=r^2\theta'$, so it suffices that $\operatorname{Im}(\overline{\beta}\beta')>0$ on each smooth piece. 

We now consider curves surrounding zeros. Let $(D_\gamma,\omega,\gamma)$ be a translation disk in a translation surface $(X,\omega)$. Let $z$ be a zero in $\operatorname{int}(D_\gamma)$, and let $F:D_\gamma\to\CC$ be the centered developing map around $z$. If $v\coloneqq F\circ\gamma$ is star shaped, we call $\gamma$ \emph{star shaped around $z$} and define its \emph{winding number around $z$} to be the winding number of $v$ around $0$.

The next example constructs a translation disk with a single zero and a prescribed star shaped developed boundary, which will serve as the local model for disk replacement.

\begin{example}[Single zero polynomial translation disk]\label{example:single-zero}
	
	Let $v:S^1\to\CC\setminus\{0\}$ be a piecewise smooth star shaped curve with winding number $n\geq2$ around $0$. Since $v$ is star shaped, its argument admits a strictly increasing lift $\theta:[0,2\pi]\to\RR$. Define
	\[
	\rho(t):=\abs{v(t)}^{1/n}e^{i\theta(t)/n}, \quad t \in [0, 2\pi].
	\]
	Since $v$ has winding number $n$, the argument of $\rho$ increases by exactly $2\pi$, so $\rho$ defines a piecewise smooth simple closed star shaped curve enclosing $0$, with $\rho^n=v$. Any other continuous $n$th root of $v$ differs from $\rho$ by multiplication by an $n$th root of unity. 
	
	Let $D_\rho\subset\CC$ be the disk bounded by $\rho$.
	Then $\widehat D_v\coloneqq (D_\rho,\dd(w^n),\rho)$ is a translation disk with boundary parametrization $\rho$ and a single zero at $0$ of order $n-1$. Its centered developing map is $F(w)=w^n$.
	
	To see that disk replacement preserves area, we compute the area of $\widehat D_v$ from its developed boundary. Let $x,y$ denote the standard coordinates on the developing plane $\CC$. Since $F\circ\rho=v$, we obtain
	\[
	\Area(\widehat D_v)
	=\frac12\int_\rho F^*(x\dd y-y\dd x)
	=\frac12\int_v(x\dd y-y\dd x).
	\]
	
\end{example}

\begin{proposition}[Star shaped boundary]\label{prop:cluster-ball-star-shaped}
	Let $V$ be a $q$--cluster and $z\in V$. Suppose that $D$ is a translation disk with zeros exactly $V$ and that one of the following holds.
	\begin{enumerate}
		\item $D=\overline{B_t(V)}$ for some $t>\diam(V)$.
		\item $D=\overline{B_t(z)}$ for some $t>2\max_{c\in V}d(z,c)$.
	\end{enumerate}
	Then the boundary $\partial D$ is star shaped around $z$.
\end{proposition}

\begin{proof}
	By \cref{lem:local-disk-model}, the developed boundary of $D$ consists of arcs of circles of radius $R_c$ centered at the developed images of the zeros $c\in V$.
	In the first case $R_c=t$, since each boundary point is at distance $t$ from its nearest zero in $V$. In the second case $R_c=t-d(z,c)$, where $c$ is the last zero along a shortest path from $z$ to the boundary point. In both cases $R_c>d(z,c)$. Let $F:D\to\CC$ be its developing map centered at $z$, and choose a positively oriented parametrization $\gamma$ of $\partial D$ such that $v=F\circ\gamma$ has unit speed. Then $v$ is piecewise smooth, and on an arc about $c$ we put $u=v-F(c)$, so that $\abs{u}=R_c$. Integrating $\omega$ along a shortest path from $z$ to $c$ and using $F(z)=0$ gives
	\[
	\abs{F(c)}\leq d(z,c)<R_c.
	\]
	Thus the disk bounded by this circle contains $0$ in its interior, so this arc avoids $0$. The positively oriented unit tangent to the circle is obtained by rotating its radius vector $u$ by $\pi/2$ and dividing by $R_c$, so $v'=iu/R_c$. Hence
	\[
	\operatorname{Im}(\overline v v')
	=\frac{R_c^2+\operatorname{Re}(\overline{F(c)}u)}{R_c}
	\geq R_c-\abs{F(c)}>0.
	\]
	Thus $v$ is star shaped, and $\partial D$ is star shaped around $z$.
\end{proof}

To cut and paste disks, we use the following gluing statement. 

\begin{proposition}[Holomorphic boundary gluing]\label{prop:holomorphic-boundary-gluing}
	Let $S_i\subset X_i$ be compact surfaces with boundary embedded in Riemann surfaces $X_i$ for $i=1,2$, and let $\phi:\partial S_1\to\partial S_2$ be a homeomorphism. Suppose that for every $x\in\partial S_1$, there are open neighborhoods $U_x\subset X_1$ of $x$ and $V_x\subset X_2$ of $\phi(x)$ and a biholomorphism $h_x:U_x\to V_x$ extending $\phi$, such that
	\[
	h_x(U_x\cap S_1)=V_x\setminus\operatorname{int}(S_2).
	\]
	Then the surface obtained by gluing $S_1$ to $S_2$ along $\phi$ carries a complex structure extending those on both pieces.
\end{proposition}

\begin{proof}
	After shrinking the neighborhoods appropriately, choose a complex coordinate $\nu_x$ on $V_x$. On the glued neighborhood, define
	\[
	\chi_x(p)=
	\begin{cases}
		\nu_x(h_x(p)),&p\in U_x\cap S_1,\\
		\nu_x(p),&p\in V_x\cap S_2.
	\end{cases}
	\]
	The two formulas agree on the glued seam. The condition on $h_x$ makes $\chi_x$ a homeomorphism onto the open set $\nu_x(V_x)$. These charts are compatible with the original complex structures. For two overlapping seam charts, $h_x$ and $h_y$ are holomorphic on open neighborhoods crossing the boundary, and both agree with $\phi$ on the boundary. The identity theorem therefore gives $h_x=h_y$ near the common boundary. On the $S_1$--side, the transition map is consequently
	\[
	\chi_y\circ\chi_x^{-1}
	=\nu_y\circ h_y\circ h_x^{-1}\circ\nu_x^{-1}
	=\nu_y\circ\nu_x^{-1}.
	\]
	On the $S_2$--side, it is already $\nu_y\circ\nu_x^{-1}$. At a seam point $p\in\partial S_1$ identified with $p'=\phi(p)\in\partial S_2$, we have $h_x(p)=h_y(p)=p'$, so the charts give $\nu_x(p')$ and $\nu_y(p')$, respectively, from either piece. Thus the same transition map $\nu_y\circ\nu_x^{-1}$ holds on both sides and on the seam, and is holomorphic on an open neighborhood crossing it.
\end{proof}

\begin{figure}[htbp]
	\centering
	\usetikzlibrary{decorations.pathreplacing}
	\begin{tikzpicture}[scale=1]
		\def\slit#1#2#3#4#5#6{%
			\draw[blue!70!black,thick] ($#1+(#2:#3)$) -- ($#1+(#2:#4)$);
			\path ($#1+(#2:{(#3+#4)/2})$) ++({#2+90}:0.27) node[font=\scriptsize,blue!70!black] {$#5$};
			\path ($#1+(#2:{(#3+#4)/2})$) ++({#2-90}:0.27) node[font=\scriptsize,blue!70!black] {$#6$};}
		\def\zr#1#2#3#4#5{\fill[red] ($#1+(#2:#3)$) circle (1.5pt); \path ($#1+(#2:#3)$) ++(#5:0.24) node[red,font=\scriptsize] {$#4$};}
		\def\ctr#1#2#3{\fill[red] #1 circle (1.5pt); \path #1 ++(#2:0.24) node[red,font=\scriptsize] {$#3$};}
		\def\cut#1#2#3#4{%
			\draw[blue!70!black,thick] #1 -- #2;
			\coordinate (cutM) at ($#1!0.5!#2$);
			\path ($(cutM)!0.22cm!90:#2$) node[font=\scriptsize,blue!70!black] {$#3$};
			\path ($(cutM)!0.22cm!-90:#2$) node[font=\scriptsize,blue!70!black] {$#4$};}
		\begin{scope}[shift={(3.02,3.25)},scale=0.72]
			\draw[thick] plot[smooth cycle,tension=0.8] coordinates {(-2.6,0.4) (-1.8,1.2) (0,1.3) (2.2,1.1) (2.8,0.1) (2.1,-0.95) (0,-1.1) (-2.2,-0.9)};
			\foreach \x/\y in {-1.6/0.5,-0.4/0.75,-1.0/-0.45,0.5/0.1,0.8/0.85}{
				\begin{scope}[shift={(\x,\y)}]
					\draw (-0.25,0.04) to[bend right=40] (0.25,0.04);
					\draw (-0.17,-0.01) to[bend left=40] (0.17,-0.01);
			\end{scope}}
			\foreach \x/\y in {-2.1/0.1,-0.9/1.0,0.2/-0.7,0.1/0.95,-0.2/-0.2} \fill (\x,\y) circle (0.9pt);
			\draw[red,thick] (1.8,-0.35) circle (0.55);
			\node[red,font=\small] at (1.85,0.5) {$\overline{B_\rho(z)}$};
			\fill[red] (1.7,-0.3) circle (1.2pt) node[left,font=\scriptsize] {$z$};
			\foreach \x/\y in {1.95/-0.12,2.08/-0.45,1.78/-0.62,1.52/-0.1} \fill (\x,\y) circle (1pt);
		\end{scope}
		\begin{scope}[shift={(9.65,3.25)},scale=0.72]
			\draw[thick] plot[smooth cycle,tension=0.8] coordinates {(-2.6,0.4) (-1.8,1.2) (0,1.3) (2.2,1.1) (2.8,0.1) (2.1,-0.95) (0,-1.1) (-2.2,-0.9)};
			\foreach \x/\y in {-1.6/0.5,-0.4/0.75,-1.0/-0.45,0.5/0.1,0.8/0.85}{
				\begin{scope}[shift={(\x,\y)}]
					\draw (-0.25,0.04) to[bend right=40] (0.25,0.04);
					\draw (-0.17,-0.01) to[bend left=40] (0.17,-0.01);
			\end{scope}}
			\foreach \x/\y in {-2.1/0.1,-0.9/1.0,0.2/-0.7,0.1/0.95,-0.2/-0.2} \fill (\x,\y) circle (0.9pt);
			\draw[red,thick] (1.8,-0.35) circle (0.55);
			\node[red,font=\small] at (1.85,0.5) {$\overline{B_\rho(z)}$};
			\fill[red] (1.7,-0.3) circle (1.2pt) node[left,font=\scriptsize] {$z$};
		\end{scope}
		\draw[->,red,thick] (5.4,3.25) -- node[above,font=\scriptsize,black] {collapse} (7.2,3.25);
		\draw[decorate,decoration={brace,amplitude=6pt},thick] (-0.05,1.3) -- (6.1,1.3);
		\draw[decorate,decoration={brace,amplitude=6pt},thick] (6.58,1.3) -- (12.73,1.3);
		\draw[->,thick] (4.32,2.6) to[bend left=35] (3.07,1.62);
		\draw[->,thick] (10.95,2.6) to[bend left=35] (9.70,1.62);
		\begin{scope}[shift={(1.02,0)},scale=0.85]
			\draw[thick] (0,0) circle (1.2);
			\fill[red] (0,0) circle (1.5pt) node[above,font=\small,red] {$z$};
			\slit{(0,0)}{-90}{0}{1.2}{a'}{a}
			\zr{(0,0)}{-20}{0.55}{w_1}{70}
			\slit{(0,0)}{-20}{0.55}{1.2}{e}{e'}
			\draw[thick] (2.6,0) circle (1.2);
			\fill[red] (2.6,0) circle (1.5pt) node[right,font=\small,red] {$z$};
			\slit{(2.6,0)}{-90}{0}{1.2}{a}{a'}
			\zr{(2.6,0)}{150}{0.3}{w_2}{250}
			\slit{(2.6,0)}{150}{0.3}{1.2}{c'}{c}
			\zr{(2.6,0)}{60}{0.55}{w_3}{-30}
			\slit{(2.6,0)}{60}{0.55}{1.2}{b'}{b}
			\draw[thick] (2.6,-2.05) circle (0.65);
			\ctr{(2.6,-2.05)}{240}{w_3}
			\slit{(2.6,-2.05)}{60}{0}{0.65}{b}{b'}
			\draw[thick] (5.0,0.1) circle (0.9);
			\ctr{(5.0,0.1)}{40}{w_2}
			\slit{(5.0,0.1)}{150}{0}{0.9}{c}{c'}
			\zr{(5.0,0.1)}{-80}{0.25}{w_4}{190}
			\slit{(5.0,0.1)}{-80}{0.25}{0.9}{d'}{d}
			\draw[thick] (5.0,-2.05) circle (0.65);
			\ctr{(5.0,-2.05)}{140}{w_4}
			\slit{(5.0,-2.05)}{-80}{0}{0.65}{d}{d'}
			\draw[thick] (0,-2.05) circle (0.65);
			\ctr{(0,-2.05)}{135}{w_1}
			\slit{(0,-2.05)}{-20}{0}{0.65}{e'}{e}
		\end{scope}
		\begin{scope}[shift={(7.65,0)},scale=0.85]
			\draw[thick] (0,0) circle (1.2);
			\ctr{(0,0)}{90}{z}
			\draw[blue!70!black,thick] (0,0) -- (0,-1.2);
			\slit{(0,0)}{-90}{0.45}{0.95}{a'}{a}
			\draw[blue!70!black,thick] (0,0) -- (-20:0.6);
			\slit{(0,0)}{-20}{0.6}{1.2}{e}{e'}
			\draw[thick] (2.6,0) circle (1.2);
			\ctr{(2.6,0)}{0}{z}
			\slit{(2.6,0)}{-90}{0}{1.2}{a}{a'}
			\slit{(2.6,0)}{150}{0}{1.2}{c'}{c}
			\slit{(2.6,0)}{60}{0}{1.2}{b'}{b}
			\draw[thick] (5.0,0.1) circle (0.9);
			\slit{(5.0,0.1)}{150}{-0.3}{0.9}{c}{c'}
			\cut{(5.260,-0.050)}{(5.156,-0.786)}{d'}{d}
			\ctr{(5.260,-0.050)}{80}{z}
			\draw[thick] (5.0,-2.05) circle (0.65);
			\cut{(5.216,-1.954)}{(5.113,-2.690)}{d}{d'}
			\ctr{(5.216,-1.954)}{60}{z}
			\draw[thick] (0,-2.05) circle (0.65);
			\slit{(0,-2.05)}{-20}{-0.55}{0.65}{e'}{e}
			\ctr{(-0.517,-1.862)}{180}{z}
			\draw[thick] (2.6,-2.05) circle (0.65);
			\slit{(2.6,-2.05)}{60}{-0.55}{0.65}{b}{b'}
			\ctr{(2.325,-2.526)}{200}{z}
		\end{scope}
	\end{tikzpicture}
	\caption{Collapsing the cluster of \cref{fig:disk-model} in the flat picture. Left: the local model of $\overline{B_\rho(z)}$. Right: since the boundary is star shaped around $z$, each disk contains the image of $z$, marked in red. Each slit is replaced by the segment from the image of $z$ to the endpoint of the slit on the boundary circle. For every slit except $d$ this simply extends the slit. Gluing the sides with the same labels as before, the six disks form a cone of angle $12\pi$ about $z$. This is a translation disk with the same boundary as $\overline{B_\rho(z)}$ and a single zero of order $5$, as on the top right.}
	\label{fig:collapse-flat}
\end{figure}
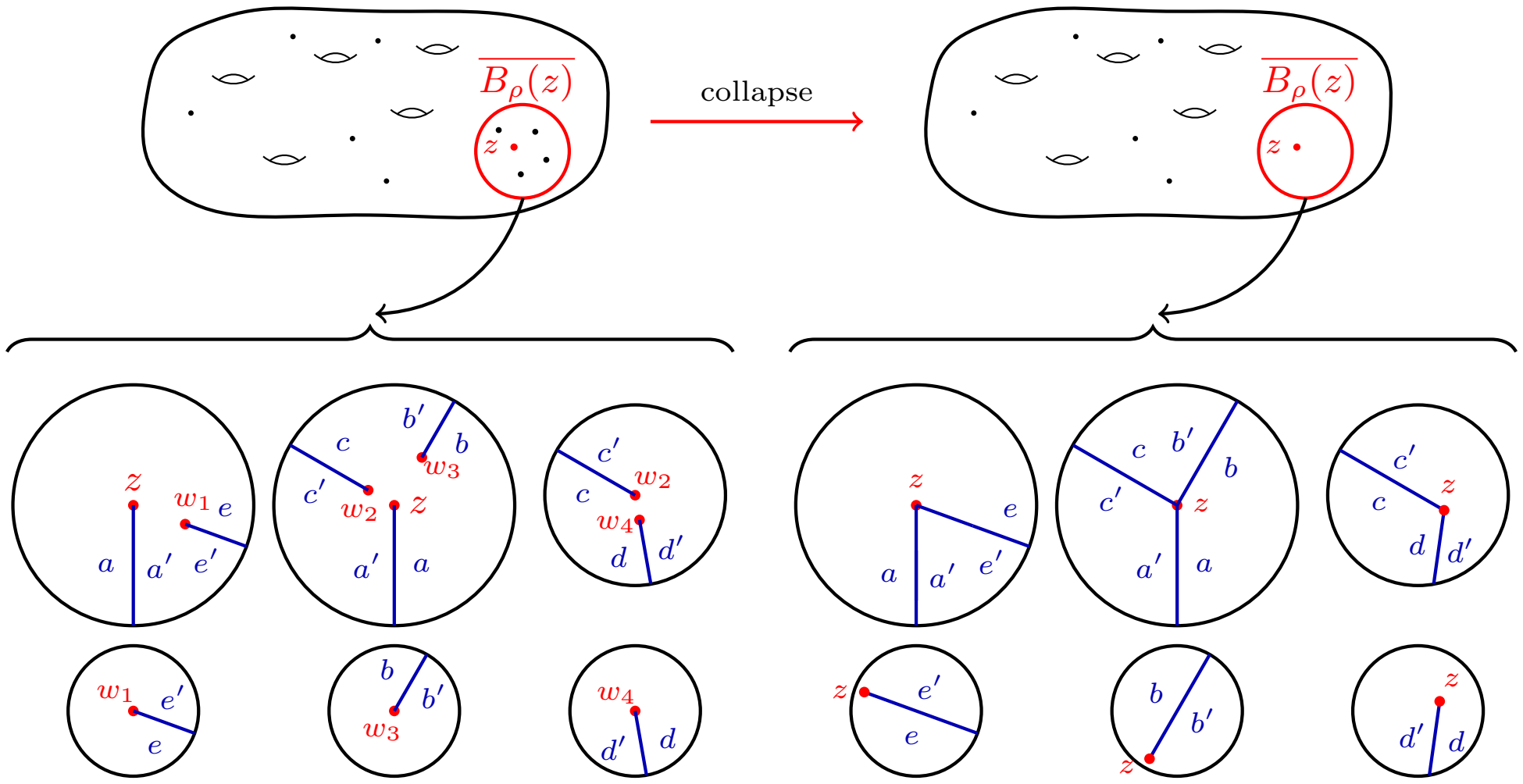

\cref{fig:collapse-flat} shows the replacement for the cluster of \cref{fig:disk-model}, in the flat picture.

\begin{proposition}[Translation disk replacement]\label{prop:translation-disk-replacement}
	Let $\gamma:S^1\to X$ be a curve that is star shaped around a zero $z$, let $F:D_\gamma\to\CC$ be the centered developing map, and let $n$ be the winding number of $\gamma$ around $z$. Set $v=F\circ\gamma$, and let $\widehat D_v=(D_\rho,\dd(w^n),\rho)$ be the translation disk from \cref{example:single-zero}, where $\rho$ is a simple closed $n$th root of $v$.
	
	Let $S=X\setminus\operatorname{int}(D_\gamma)$, and glue $D_\rho$ to $S$ by identifying $\gamma(t)$ with $\rho(t)$ for every $t\in S^1$. Then the resulting surface
	\[
	X'=(S\sqcup D_\rho)/\!\sim
	\]
	admits a translation structure $\omega'$ agreeing with $\omega$ on $S$ and with $\dd(w^n)$ on $D_\rho$. This replacement preserves the genus and area of the surface and replaces all zeros in $\operatorname{int}(D_\gamma)$ by a single zero of order $n-1$.
\end{proposition}

\begin{proof}
	We apply \cref{prop:holomorphic-boundary-gluing} to $S\subset X$ and the disk $D_\rho\subset\CC$ underlying $\widehat D_v$, with boundary identification $\phi(\gamma(t))=\rho(t)$. Fix $x=\gamma(t_0)$. The developing map $F$ extends holomorphically to a neighborhood of $x$ by taking a local primitive of $\omega$. Since $F(x)\neq0$, it admits a local holomorphic $n$th root $h_x$, chosen so that $h_x(x)=\rho(t_0)$. The equality $h_x(\gamma(t))^n=F(\gamma(t))=\rho(t)^n$ and continuity give $h_x(\gamma(t))=\rho(t)$ near $t_0$. Moreover,
	\[
	\dd h_x=\frac{\dd F}{nh_x^{n-1}}\neq0,
	\]
	since $\omega=\dd F$ is nonvanishing on the boundary. After shrinking its domain $U_x$, the map $h_x:U_x\to V_x=h_x(U_x)\subset\CC$ is biholomorphic.
	
	Since $h_x$ maps the positively oriented boundary $\gamma$ to $\rho$, it maps the $D_\gamma$--side to the $D_\rho$--side. Thus
	\[
	h_x(U_x\cap S)=V_x\setminus\operatorname{int}(D_\rho).
	\]
	\cref{prop:holomorphic-boundary-gluing} therefore gives a complex structure on $X'$. Finally,
	\[
	h_x^*\dd(w^n)=\dd(h_x^n)=\dd F=\omega,
	\]
	so $\omega$ on $S$ and $\dd(w^n)$ on $D_\rho$ glue to a holomorphic $1$--form $\omega'$ on $X'$.
	
	The inserted disk has a single zero at $w=0$ of order $n-1$, while all zeros outside $D_\gamma$ remain unchanged. Since we have replaced a topological disk by another disk, the genus is unchanged.
	
	Finally, the area formula above and \cref{example:single-zero} give
	\[
	\Area(D_\gamma)=\frac12\int_v(x\dd y-y\dd x)=\Area(\widehat D_v).
	\]
	Since the translation structure is unchanged outside the replaced disk, the total area is preserved.
\end{proof}

It remains to record the excised translation disk. To capture the geometry of each original cluster disk, we construct a polynomial translation plane with finitely many zeros containing a copy of that disk up to translation equivalence.

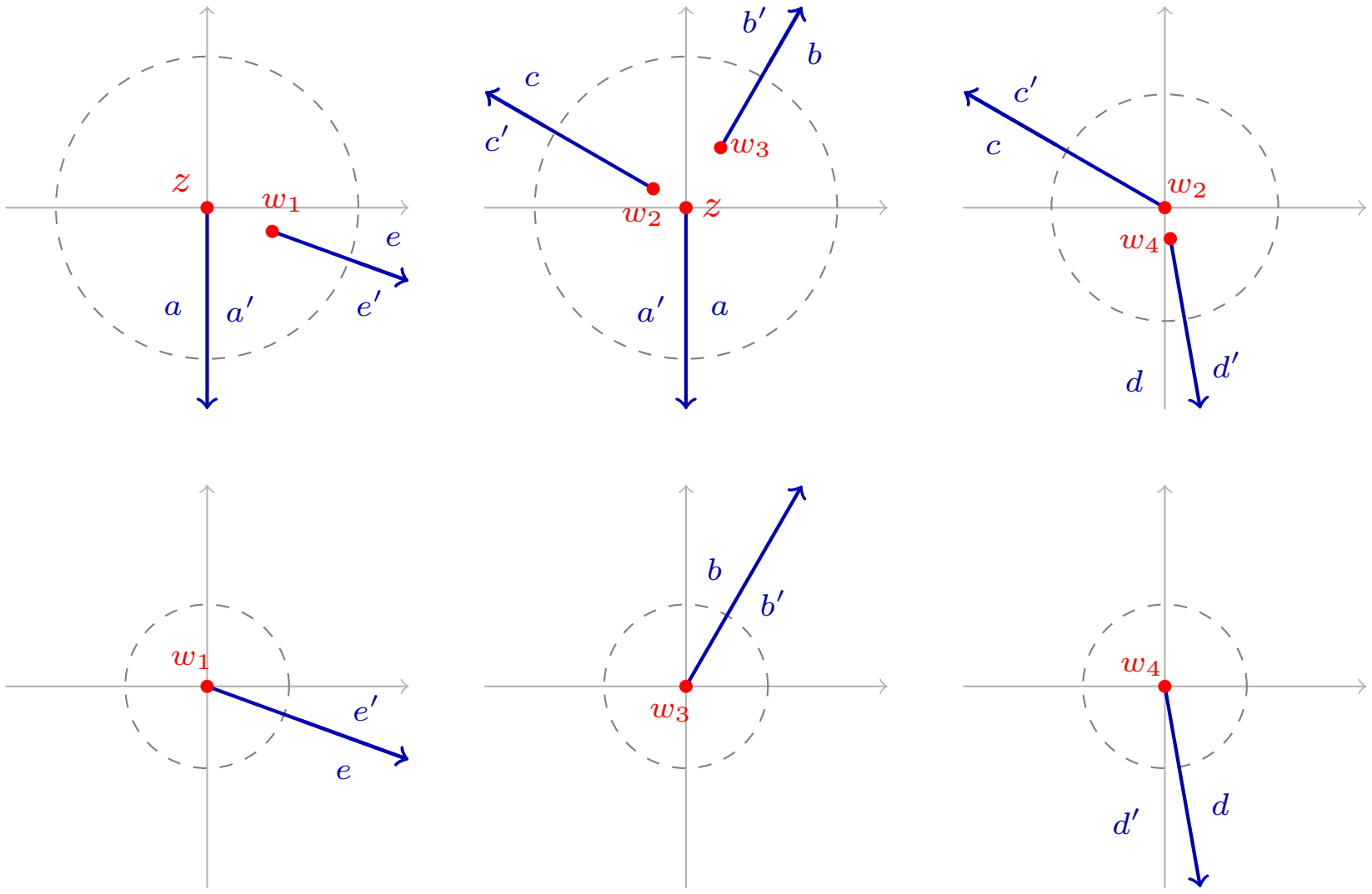
\begin{figure}[htbp]
	\centering
	\begin{tikzpicture}[scale=1]
		\def\slit#1#2#3#4#5#6{%
			\draw[blue!70!black,thick,->] ($#1+(#2:#3)$) -- ($#1+(#2:#4)$);
			\path ($#1+(#2:{(#3+#4)/2})$) ++({#2+90}:0.27) node[font=\scriptsize,blue!70!black] {$#5$};
			\path ($#1+(#2:{(#3+#4)/2})$) ++({#2-90}:0.27) node[font=\scriptsize,blue!70!black] {$#6$};}
		\def\zr#1#2#3#4#5{\fill[red] ($#1+(#2:#3)$) circle (1.5pt); \path ($#1+(#2:#3)$) ++(#5:0.24) node[red,font=\scriptsize] {$#4$};}
		\def\ctr#1#2#3{\fill[red] #1 circle (1.5pt); \path #1 ++(#2:0.24) node[red,font=\scriptsize] {$#3$};}
		\begin{scope}[shift={(0,0)}]
			\draw[gray!60,thin,->] (-1.6,0) -- (1.6,0);
			\draw[gray!60,thin,->] (0,-1.6) -- (0,1.6);
			\draw[gray,dashed] (0,0) circle (1.2);
			\slit{(0,0)}{-90}{0}{1.6}{a'}{a}
			\draw[blue!70!black,thick,->] (-20:0.55) -- (-20:1.7);
			\slit{(0,0)}{-20}{1.25}{1.7}{e}{e'}
			\fill[red] (0,0) circle (1.5pt) node[above left,font=\small,red] {$z$};
			\zr{(0,0)}{-20}{0.55}{w_1}{70}
		\end{scope}
		\begin{scope}[shift={(3.8,0)}]
			\draw[gray!60,thin,->] (-1.6,0) -- (1.6,0);
			\draw[gray!60,thin,->] (0,-1.6) -- (0,1.6);
			\draw[gray,dashed] (0,0) circle (1.2);
			\slit{(0,0)}{-90}{0}{1.6}{a}{a'}
			\draw[blue!70!black,thick,->] (150:0.3) -- (150:1.84);
			\slit{(0,0)}{150}{1.3}{1.84}{c'}{c}
			\draw[blue!70!black,thick,->] (60:0.55) -- (60:1.84);
			\slit{(0,0)}{60}{1.3}{1.84}{b'}{b}
			\fill[red] (0,0) circle (1.5pt) node[right,font=\small,red] {$z$};
			\zr{(0,0)}{150}{0.3}{w_2}{250}
			\zr{(0,0)}{60}{0.55}{w_3}{0}
		\end{scope}
		\begin{scope}[shift={(7.6,0)}]
			\draw[gray!60,thin,->] (-1.6,0) -- (1.6,0);
			\draw[gray!60,thin,->] (0,-1.6) -- (0,1.6);
			\draw[gray,dashed] (0,0) circle (0.9);
			\draw[blue!70!black,thick,->] (150:0) -- (150:1.84);
			\slit{(0,0)}{150}{1}{1.84}{c}{c'}
			\draw[blue!70!black,thick,->] (-80:0.25) -- (-80:1.62);
			\path ($(-80:1.31)+(10:0.27)$) node[font=\scriptsize,blue!70!black] {$d'$};
			\path ($(-80:1.31)+(-170:0.48)$) node[font=\scriptsize,blue!70!black] {$d$};
			\ctr{(0,0)}{40}{w_2}
			\zr{(0,0)}{-80}{0.25}{w_4}{190}
		\end{scope}
		\begin{scope}[shift={(0,-3.8)}]
			\draw[gray!60,thin,->] (-1.6,0) -- (1.6,0);
			\draw[gray!60,thin,->] (0,-1.6) -- (0,1.6);
			\draw[gray,dashed] (0,0) circle (0.65);
			\draw[blue!70!black,thick,->] (-20:0) -- (-20:1.7);
			\slit{(0,0)}{-20}{0.8}{1.7}{e'}{e}
			\ctr{(0,0)}{120}{w_1}
		\end{scope}
		\begin{scope}[shift={(3.8,-3.8)}]
			\draw[gray!60,thin,->] (-1.6,0) -- (1.6,0);
			\draw[gray!60,thin,->] (0,-1.6) -- (0,1.6);
			\draw[gray,dashed] (0,0) circle (0.65);
			\slit{(0,0)}{60}{0}{1.84}{b}{b'}
			\ctr{(0,0)}{240}{w_3}
		\end{scope}
		\begin{scope}[shift={(7.6,-3.8)}]
			\draw[gray!60,thin,->] (-1.6,0) -- (1.6,0);
			\draw[gray!60,thin,->] (0,-1.6) -- (0,1.6);
			\draw[gray,dashed] (0,0) circle (0.65);
			\draw[blue!70!black,thick,->] (0,0) -- (-80:1.62);
			\path ($(-80:1.0)+(10:0.27)$) node[font=\scriptsize,blue!70!black] {$d$};
			\path ($(-80:1.0)+(-170:0.48)$) node[font=\scriptsize,blue!70!black] {$d'$};
			\ctr{(0,0)}{140}{w_4}
		\end{scope}
	\end{tikzpicture}
	\caption{The polynomial translation plane of the cluster in \cref{fig:disk-model}, in the flat picture. Each disk of the local model, drawn dashed, is replaced by a whole plane, and each slit is extended to a ray. The axes of all six planes are parallel, so rays with the same label are parallel. Gluing the rays with the same labels as in \cref{fig:disk-model} gives a translation surface homeomorphic to $\CC$ whose only zeros are $z,w_1,\dots,w_4$, and which contains $\overline{B_\rho(z)}$.}
	\label{fig:plane-flat}
\end{figure}

\Cref{fig:plane-flat} illustrates the plane for the cluster of \cref{fig:disk-model} in the flat picture.

\begin{proposition}[Polynomial translation plane model]\label{prop:polynomial-coord}
	Let $\gamma:S^1\to X$ be a curve that is star shaped around a zero $z$. Then $(D_\gamma,\omega)$ is translation equivalent to a translation disk $D$ inside a polynomial translation plane $T$ with no zeros outside $D$. The image of $z$ distinguishes a root of $T$. If $\gamma$ and $\gamma'$ are joined by a homotopy through curves star shaped around $z$, the associated rooted translation planes are translation equivalent.
\end{proposition}

\begin{proof}
	Fix $\gamma$ as above, let $F:D_\gamma\to\CC$ be its developing map centered at $z$, and let $n$ be the winding number of $\gamma$ around $z$.
	We construct a compact Riemann surface of genus zero containing $D_\gamma$, on which $F$ extends to a meromorphic function with a single pole of order $n$.
	
	Let $v=F\circ\gamma$. By \cref{example:single-zero}, there is a piecewise smooth simple closed curve $\rho:S^1\to\CC\setminus\{0\}$ satisfying $\rho^n=v$, which bounds a planar disk $D_\rho$. Let $E:=\widehat\CC\setminus\operatorname{int}(D_\rho)$. We glue $E$ to $D_\gamma$ by identifying $\gamma(t)$ with $\rho(t)$ for every $t\in S^1$, obtaining
	\[
	Y=(D_\gamma\sqcup E)/\!\sim.
	\]
	Topologically, $Y$ is a sphere.
	
	Apply \cref{prop:holomorphic-boundary-gluing} to $D_\gamma\subset X$ and $E\subset \widehat{\CC}$ using the local roots $h_x$ as in \cref{prop:translation-disk-replacement}. Thus $Y$ is a compact Riemann surface of genus zero.
	
	Define $\widehat F:Y\to\widehat\CC$ by
	\[
	\widehat F=
	\begin{cases}
		F&\text{on }D_\gamma,\\
		w^n&\text{on }E.
	\end{cases}
	\]
	In the holomorphic coordinates used for the gluing, both expressions are given by $w^n$. Thus $\widehat F$ is meromorphic on $Y$, with a single pole of order $n$ at $\infty\in E$.
	
	Define the translation plane
	\[
	T=\bigl(Y\setminus\{\infty\},\dd{\widehat F}\bigr),
	\]
	rooted at $z$, and let $D\subset T$ be the embedded copy of $D_\gamma$. Since $\dd{\widehat F}=\omega$ on $D_\gamma$, the inclusion is a translation equivalence preserving the root onto $D$. On the attached exterior $E\setminus\{\infty\}$, the differential is $\dd(w^n)$, which is nonvanishing because $0\in\operatorname{int}(D_\rho)$. Thus $T$ has no zeros outside $D$.
	
	Since $Y$ has genus zero, choose a biholomorphism $\psi:Y\to\widehat\CC$ such that $\psi(z)=0$ and $\psi(\infty)=\infty$. Then $P:=\widehat F\circ\psi^{-1}$ is a meromorphic function on $\widehat\CC$ with a single pole at infinity, of order $n$. Therefore $P$ is a polynomial of degree $n$. Since $\psi^*(\dd P)=\dd{\widehat F}$, the restriction of $\psi$ to $Y\setminus\{\infty\}$ is a translation equivalence preserving the root from $T$ to $(\CC,\dd P)$.
	
	The replacement in \cref{prop:translation-disk-replacement} preserves genus and all zeros outside $D_\gamma$, so the zeros in $D_\gamma$ have total order $n-1$. In particular, if $D_\gamma$ contains exactly $q$ simple zeros, then $\deg P=n=q+1$.
	
	Finally, we show that the rooted translation plane is well-defined. Any other choice of the $n$th root $\rho$ has the form $\widetilde\rho=\zeta\rho$, where $\zeta^n=1$. The resulting Riemann surface $\widetilde Y$ constructed with $\widetilde\rho$ is biholomorphic to $Y$ via the map $Y\to\widetilde Y$ that is the identity on $D_\gamma$ and multiplication by $\zeta$ on $E$. Since $(\zeta w)^n=w^n$, this map also preserves the extended meromorphic function. Thus the pair $(Y,\widehat F)$ is independent of the choice of $\rho$ up to isomorphism. Restricting this isomorphism to the complements of infinity gives a translation equivalence preserving the root of the resulting planes.
	
	For independence under a homotopy through curves star shaped around $z$, extend $F$ to a neighborhood of $D_\gamma$. On a sufficiently small annular collar of $\gamma$, both $F$ and $\dd F$ are nonvanishing. Since $F$ has winding number $n$ on this collar, it admits a single-valued $n$th root $h$. The root curve $h\circ\gamma$ is simple, so, after shrinking the collar, $h$ is a holomorphic coordinate there.
	
	For any sufficiently nearby curve in the homotopy, the curve lies in this collar, and $F$ is the centered developing map on the disk it bounds. Both sphere completions are therefore glued using the same coordinate $h$, with extended developing map $h^n$. Identifying the common interior and exterior by the identity, and using $h$ on the portions swept across the boundary, gives an isomorphism of the completions preserving the meromorphic function, the root, and infinity. Thus the rooted translation plane is locally constant along the homotopy, and hence constant throughout it.
\end{proof}

\begin{definition}[Polynomial translation plane model of a cluster]\label{def:cluster-model}
	Let $V$ be any isolated $q$--cluster and put $\rho=\diam(V)$. By isolation, for all sufficiently small $\epsilon>0$, the closed $(\rho+\epsilon)$--neighborhood of $V$ is still an embedded disk with zeros exactly $V$. Its boundary is star shaped around every $z\in V$ by the first case of \cref{prop:cluster-ball-star-shaped}. Fix $z\in V$. We denote by $p(V)\in\calP_q$ the plane obtained from \cref{prop:polynomial-coord} after forgetting the root.
\end{definition}

We show that $p(V)$ is independent of the choices of $\epsilon$ and $z$. For fixed $z$, the disks corresponding to two choices of $\epsilon$ are nested. In the surgery below, the defining disk is likewise contained in the interior of $\overline{B_{3Ls}(z)}$, since $2\rho+\epsilon<3Ls$ for $\rho\leq Ls$ and sufficiently small $\epsilon$. In either comparison, both boundaries are star shaped around $z$ by \cref{prop:cluster-ball-star-shaped} and have winding number $n=q+1$ by the proof of \cref{prop:polynomial-coord}. By the argument principle, the developing map $F$ centered at $z$ has no zeros in the intervening annulus. Since its winding number is $n$, it admits a single-valued $n$th root there. This root maps each boundary to a simple closed curve winding once around $0$. By the argument principle it maps the annulus biholomorphically onto the region between these curves, so the two completions agree by the gluing argument above.

Now fix $\epsilon$ and let $z'\in V$. For $0\leq u\leq1$, put $F_u=F-uF(z')$. For every $c\in V$ we have $\abs{F_u(c)}\leq (1-u)d(z,c)+u d(z',c)\leq\rho<\rho+\epsilon$, so the developed boundary remains star shaped throughout by the calculation in \cref{prop:cluster-ball-star-shaped}. For a sufficiently small change $F_u\mapsto F_u+a$, the map $w\mapsto w(1+a/w^n)^{1/n}$, with the branch near $1$, identifies the two exteriors. It extends the identity on the disk and preserves the differential. Thus the unrooted plane is locally constant in $u$, so the choices $z$ and $z'$ give the same $p(V)$.

The identification of $V$ with the zeros of $p(V)$ preserves pairwise distances. In either surface a path joining two of these zeros that leaves the defining disk has length at least $2(\rho+\epsilon)$, since its initial and terminal segments each have length at least $\rho+\epsilon$. Shortest paths in $X$ between zeros of $V$ have length at most $\rho$ and hence lie in the disk, where the two flat metrics agree. In particular, $\diam(p(V))=\diam(V)$.

\begin{definition}[Period coordinates and measure on $\calP_q$]\label{def:plane-period-coordinates}
	Let $\calP_q$ be the space of polynomial translation planes with exactly $q$ simple zeros, taken up to translation isomorphism. Locally name the zeros of a plane $T=(\CC,\eta)$ as $\Sigma=\{c_0,\ldots,c_{q-1}\}$, and choose an integral basis $\alpha_1,\ldots,\alpha_{q-1}$ of $H_1(T,\Sigma;\ZZ)$. The relative periods
	\[
	T\longmapsto\left(\int_{\alpha_1}\eta,\ldots,\int_{\alpha_{q-1}}\eta\right)\in\CC^{q-1}
	\]
	give local period coordinates. At a plane with symmetries, the corresponding local model for $\calP_q$ is obtained by identifying tuples of period coordinates related by those symmetries. In a polynomial representative $\eta=\dd P$, paths $\alpha_j$ from $c_0$ to $c_j$ form an integral basis, since the plane is contractible, the boundary map $H_1(T,\Sigma;\ZZ)\to\widetilde H_0(\Sigma;\ZZ)$ is an isomorphism, and it sends $\alpha_j$ to the basis element $[c_j]-[c_0]$. They give the coordinates $P(c_j)-P(c_0)$. We equip $\calP_q$ with the topology defined by these charts.
	
	Define the \emph{Masur--Veech measure} $\mu_q$ on $\calP_q$ by Lebesgue measure in integral period coordinates, normalized so that $(\ZZ+i\ZZ)^{q-1}$ has covolume $1$. For a local quotient $U/G$ by a finite symmetry group $G$, use the pushforward of Lebesgue measure on $U$ divided by $\abs{G}$. Changes of integral basis have determinant $\pm 1$, so these local measures agree on overlaps and are independent of the choices. Zeros of planes are unnamed unless stated otherwise; the space with named zeros carries the pullback of $\mu_q$ under the map forgetting the names.
\end{definition}

Write $\calP_q^\bullet$ for the space of rooted polynomial translation planes with exactly $q$ simple zeros, taken up to translation isomorphism preserving the root. For a Borel region $I\subset\calP_q$, write $I^\bullet$ for its inverse image under the map forgetting the root. The map forgetting the root is a finite orbifold cover of degree $q$. Equip $\calP_q^\bullet$ with the pullback $\mu_q^\bullet$ of $\mu_q$, so that $\mu_q^\bullet(I^\bullet)=q\mu_q(I)$. Write $\calP_q^{\bullet,\mathrm{n}}$ for the space of rooted planes whose non-root zeros are named $c_1,\ldots,c_{q-1}$. Forgetting the names is a cover $\calP_q^{\bullet,\mathrm{n}}\to\calP_q^\bullet$ of degree $(q-1)!$, and we equip $\calP_q^{\bullet,\mathrm{n}}$ with the pullback of $\mu_q^\bullet$.

Two polynomial translation planes $(\CC,\dd P)$ and $(\CC,\dd Q)$ are translation equivalent if and only if
\[
P(w)=Q(aw+b)+C
\]
for some $a\in\CC^*$ and $b,C\in\CC$. 
This holds because every biholomorphism of $\CC$ is affine, $f(w)=aw+b$ with $a\in\CC^*$ and $b\in\CC$, and $f^*(\dd Q)=\dd(Q\circ f)$ equals $\dd P$ exactly when $Q\circ f$ and $P$ differ by a constant. 
For rooted planes whose roots are at $0$, rooted translation equivalence means $b=0$. If also $P(0)=Q(0)=0$, then $C=0$.

\begin{remark}\label{rem:plane-topology}
	A rooted polynomial translation plane has a representative $\eta=p(w)\dd w$ with $p$ monic and the root at $0$. Its remaining zeros form an unordered configuration of $q-1$ distinct points in $\CC\setminus\{0\}$. This representative is unique up to $w\mapsto\zeta w$ with $\zeta^{q+1}=1$, since an affine change of coordinate $w\mapsto aw+b$ preserves the conditions that $p$ is monic and the root is at $0$ only if $b=0$ and $a^{q+1}=1$. Hence $\calP_q^\bullet$ is homeomorphic to the quotient of this configuration space by these rotations. Pulling back $\mu_q^\bullet$ under the quotient map gives a measure on the configuration space. Name the remaining zeros $c_1,\ldots,c_{q-1}$, write $c=(c_1,\ldots,c_{q-1})\in\CC^{q-1}$, put $c_0=0$, and let $P$ be the primitive of $p$ with $P(0)=0$, so that $p(w)=w\prod_{j=1}^{q-1}(w-c_j)$. By \cref{def:plane-period-coordinates}, the period coordinates of the plane determined by $c$ are $u_i=\int_0^{c_i}p(w)\,\dd w=P(c_i)$. Since the measure is Lebesgue in these coordinates, its density in the zero positions is the real Jacobian of $c\mapsto u(c)$. This map is holomorphic, so the density is $\abs{\det J(c)}^2$, where $J(c)$ is its complex derivative. Put $n=q-1$. Since $p(c_i)=0$, differentiating $u_i=\int_0^{c_i}p(w)\,\dd w$ gives
	\[
	J(c)=
	\begin{pmatrix}
		\dfrac{\partial u_1}{\partial c_1} & \cdots & \dfrac{\partial u_1}{\partial c_n} \\[4pt]
		\vdots & \ddots & \vdots \\[2pt]
		\dfrac{\partial u_n}{\partial c_1} & \cdots & \dfrac{\partial u_n}{\partial c_n}
	\end{pmatrix},
	\qquad
	\frac{\partial u_i}{\partial c_j}
	=-\int_0^{c_i} w\prod_{\substack{1\le k\le n\\ k\ne j}}(w-c_k)\,\dd w.
	\]
	To compute $\det J(c)$, observe that each entry is a linear functional indexed by $i$ applied to a polynomial indexed by $j$:
	\[
	\frac{\partial u_i}{\partial c_j}=\Lambda_i(\varphi_j),
	\qquad
	\varphi_j(w)=\prod_{\substack{1\le k\le n\\ k\ne j}}(w-c_k),
	\qquad
	\Lambda_i(\varphi)=-\int_0^{c_i} w\,\varphi(w)\,\dd w .
	\]
	Each $\varphi_j$ lies in the space $\CC[w]_{<n}$ of polynomials of degree less than $n$, and each $\Lambda_i$ is linear on this space. Hence $J(c)$ is the matrix of the composition of the linear maps
	\[
	\CC^n\longrightarrow\CC[w]_{<n}\longrightarrow\CC^n,\qquad
	e_j\longmapsto\varphi_j\longmapsto\bigl(\Lambda_1(\varphi_j),\ldots,\Lambda_n(\varphi_j)\bigr),
	\]
	and it is the product of the matrices of these two maps in the basis $1,w,\ldots,w^{n-1}$. For the first map, let $A$ be the $n\times n$ matrix whose $j$th row lists the coefficients of $\varphi_j$ in ascending powers of $w$, so that $A_{jm}$ is the coefficient of $w^{m-1}$ in $\varphi_j$; the matrix of $e_j\mapsto\varphi_j$ is then $A^{\mathsf T}$. For the second map, integrating term by term gives $\Lambda_i(w^{m-1})=-c_i^{m+1}/(m+1)$, which is the $(i,m)$ entry of $-VD$ for the matrices $V$ and $D$ below. Therefore
	\[
	J(c)=-VDA^{\mathsf T},\qquad \det J(c)=(-1)^n\det V\,\det D\,\det A,
	\]
	where
	\[
	V=\begin{pmatrix}
		c_1^2 & c_1^3 & \cdots & c_1^q \\
		\vdots & \vdots & & \vdots \\
		c_n^2 & c_n^3 & \cdots & c_n^q
	\end{pmatrix},\qquad
	D=\begin{pmatrix}
		1/2 & 0 & \cdots & 0 \\
		0 & 1/3 & \ddots & \vdots \\
		\vdots & \ddots & \ddots & 0 \\
		0 & \cdots & 0 & 1/q
	\end{pmatrix},
	\]
	and
	\[
	A^{\mathsf T}=\begin{pmatrix}
		A_{11} & \cdots & A_{n1} \\
		\vdots & \ddots & \vdots \\
		A_{1n} & \cdots & A_{nn}
	\end{pmatrix}.
	\]
	Thus $\det D=1/q!$ and $\det V=\prod_{i=1}^{n}c_i^2\prod_{1\leq i<j\leq n}(c_j-c_i)$. Since $\varphi_j(c_i)=0$ for $i\ne j$, evaluating $\varphi_1,\ldots,\varphi_n$ at $c_1,\ldots,c_n$ gives
	\[
	\begin{pmatrix}
		1 & c_1 & \cdots & c_1^{n-1} \\
		\vdots & \vdots & & \vdots \\
		1 & c_n & \cdots & c_n^{n-1}
	\end{pmatrix} A^{\mathsf T}
	=
	\begin{pmatrix}
		\prod_{k\neq 1}(c_1-c_k) & \cdots & 0 \\
		\vdots & \ddots & \vdots \\
		0 & \cdots & \prod_{k\neq n}(c_n-c_k)
	\end{pmatrix}.
	\]
	Taking determinants gives $\det A=(-1)^{n(n-1)/2}\prod_{1\leq i<j\leq n}(c_j-c_i)$. Substituting these three determinants and using $c_0=0$ gives
	\[
	\det J(c)=\frac{(-1)^{q(q-1)/2}}{q!}\prod_{0\le i<j\le q-1}(c_j-c_i)^2.
	\]
	Consequently, $\mu_q^\bullet$ pulls back to the measure on the ordered configuration space with density
	\[
	\frac{1}{(q!)^2}\prod_{0\leq i<j\leq q-1}\abs{c_j-c_i}^4
	\]
	with respect to Lebesgue measure on $\CC^{q-1}$. In particular, it is not Lebesgue measure in the zero positions. The ordered configuration space covers $\calP_q^\bullet$ with generic degree $(q-1)!\,(q+1)$, from the orderings of $c_1,\ldots,c_{q-1}$ and the rotations, and it covers $\calP_q$ with generic degree $q!\,(q+1)$.
\end{remark}

\begin{remark}\label{rem:LL-count}
	Recall from \cref{rem:plane-topology} that a rooted plane in $\calP_q^\bullet$ has a representative $\bigl(\CC,P'(w)\,\dd w\bigr)$ with $P'(w)=w\prod_{j=1}^{q-1}(w-c_j)$, where $P'$ is unique up to the rotations $w\mapsto\zeta w$ with $\zeta^{q+1}=1$. The period map $\calP_q^{\bullet,\mathrm{n}}\to\CC^{q-1}$ sends a rooted plane with named zeros to $u=(u_1,\ldots,u_{q-1})$, where $u_i=P(c_i)-P(0)$ are the differences of the critical values of $P$. Outside a null set, this map has degree $(q+1)^{q-2}$: when the $u_i$ are distinct and nonzero, exactly $(q+1)^{q-2}$ points of $\calP_q^{\bullet,\mathrm{n}}$ have periods $u$. We use this in \cref{prop:plane-length-shell-volume} and \cref{calculations}.
	
	To see this, note that the map $c\mapsto u(c)$ of \cref{rem:plane-topology} has exactly $(q+1)^{q-1}$ preimages over such $u$. This follows from~\cite[Proposition~(2.4)]{Looijenga74}, which counts the monic centered polynomials of degree $q+1$ with given distinct critical values: after rescaling, each of them becomes a unique polynomial in the normalization of \cref{rem:plane-topology} by moving the critical point corresponding to the root to the origin. Since the rotations act freely on $c$ outside a null set, dividing by $q+1$ gives the degree $(q+1)^{q-2}$.
	
	This count has a long history and has been obtained in several ways. Hurwitz counted the corresponding factorizations of a cycle into transpositions~\cite{Hurwitz1891}, D\'enes related these factorizations to labelled trees~\cite{Denes59}, and Looijenga computed the count as the degree of the critical value map; see also~\cite{LZ04}. Since the periods along the shortest spanning tree of the zeros are period coordinates on $\calP_q$, as in \cref{calculations}, recording a plane by this tree again relates the count to trees.
\end{remark}

Fix pairwise disjoint Borel regions $I_1,\ldots,I_k\subset\calP_q$ of finite $\mu_q$--measure and bounded diameter. Choose $L>0$ such that $\diam(T)\leq L$ for every $T\in I_1\cup\cdots\cup I_k$, fix integers $r_i\geq0$, and put $K=\sum_{i=1}^k r_i$. Let $\calH=\calH_g(\beta,1^{n_g})$ be an $M$--bounded unit-area stratum, with $n_g\geq qK$, and put $s=s_{q,g}$ and $r=Ls$. Set $B=10L$ as in \cref{lem:cluster-disk-isolation}, and set
\[
R=3r,\qquad \Hgen=\calH_{\Gen}(B),\qquad
\calH'=\calH_g(\beta,q^K,1^{n_g-qK}).
\]

\begin{definition}
	Let $\widehat\calH$ consist of triples $(X,\omega,\Gamma)$, where
	$(X,\omega)\in \Hgen$ and
	\[
	\Gamma=((V_{i,j},z_{i,j}))_{1\le i\le k,\;1\le j\le r_i}
	\]
	is an ordered collection of distinct isolated $q$--clusters with roots
	$z_{i,j}\in V_{i,j}$ and $p_g(V_{i,j})\in I_i$. Equip $\widehat\calH$
	with the pullback of Masur--Veech measure under the forgetful projection.
\end{definition}

Let $(X,\omega,\Gamma)\in\widehat\calH$. Since
\[
\diam(V_{i,j})
=s\diam(p_g(V_{i,j}))\le r,
\]
the disks $B_R(z_{i,j})$ satisfy the hypotheses of
\cref{prop:cluster-ball-star-shaped,prop:translation-disk-replacement,prop:polynomial-coord} and are pairwise disjoint by \cref{lem:cluster-disk-isolation}.
Collapse them simultaneously to obtain $(X',\omega')\in\calH'$, and let
$T_{i,j}\in D_sI_i^\bullet$ be their original rooted plane models.
Define
\[
\Phi:\widehat \calH\longrightarrow
\calH'\times\prod_{i=1}^k(D_sI_i^\bullet)^{r_i},
\qquad
(X,\omega,\Gamma)\longmapsto
\bigl((X',\omega'),(T_{i,j})_{i,j}\bigr).
\]
We extend $\Phi$ to surfaces of any area by rescaling: for $(X,\omega,\Gamma)\in\widehat\calH$ and $\lambda>0$, set
\[
\Phi(X,\lambda\omega,\Gamma)=\bigl((X',\lambda\omega'),(D_\lambda T_{i,j})_{i,j}\bigr).
\]
To count preimages under $\Phi$, we use namings of the zeros (\cref{def:naming}). Let $n_q$ be the number of zeros of order $q$ in $\beta$. Given a named surface $(X,\omega,f)$ in $\calH$, suppose that $\Phi$ collapses the clusters with roots $x_1,\ldots,x_K$, where $f(x_i)=(1,j_i)$ with $j_1<\cdots<j_K$, and let $y_i$ be the zero of order $q$ that replaces the cluster of $x_i$. We name the collapsed surface by setting $f'(y_i)=(q,n_q+i)$, giving the remaining simple zeros the names $(1,1),\ldots,(1,n_g-qK)$ in the order of their names under $f$, and keeping the names of all other zeros.

Conversely, let $((X',\omega',f'),(T_{i,j})_{i,j})$ be a named point in the image of $\Phi$. Its preimages are obtained by cutting out a disk around each zero named $(q,n_q+i)$ with $i\leq K$, and gluing in a disk from one of the planes $T_{i,j}$. To determine a named preimage, it suffices to choose names for the $qK$ simple zeros in the glued disks among the $n_g$ names $(1,j)$, which can be done in $n_g!/(n_g-qK)!$ ways, since the planes are glued to the zeros $(q,n_q+1),\ldots,(q,n_q+K)$ in increasing order of their root names, and the remaining simple zeros receive the remaining names in increasing order. At each opening we also choose one of the $q+1$ gluings given by the deck rotations of $w\mapsto w^{q+1}$. Denote this finite set of choices by $\mathcal M$, so that
\[
\abs{\mathcal M}
=\frac{n_g!}{(n_g-qK)!}(q+1)^K.
\]
Outside the null set of planes invariant under a rotation $w\mapsto e^{2\pi ik/(q+1)}w$ with $1\leq k\leq q$, distinct choices give distinct preimages. Moreover, every choice gives a point of $\widehat\calH$, since by \cref{lem:cluster-disk-isolation} the glued disks lie in disjoint buffers around the collapsed zeros. Hence $\abs{\mathcal M}$ is the number of preimages of almost every point in the image of $\Phi$. We call the restriction of $\Phi$ to a set on which these naming and gluing choices are fixed a \emph{local branch} of $\Phi$; on a local branch, $\Phi$ is injective.

\subsection{Measure and volume of the collapsing map}
\label{subsec:collapse-fibers}

We compute the factorial moments from the volume of $\widehat\calH$. We first relate this volume to the number of ordered cluster tuples and prove local measure preservation. Together with the count of preimages above, an estimate for the image of $\Phi$ gives the required volume comparison.

For a Borel region $I\subset\calP_q$, let $N_g(I)$ be the count of \cref{subsec:axiomatic-poisson} for $\eta_g=\Xi_g$, so that $N_g(I)(X,\omega)=\Xi_g(X)(I)$, and write
\[
Y_{g,r_1,\ldots,r_k}=\prod_{i=1}^k\bigl(N_g(I_i)\bigr)_{r_i}.
\]
Here $(x)_r=x(x-1)\cdots(x-r+1)$ denotes the falling factorial, with $(x)_0=1$. Thus $Y_{g,r_1,\ldots,r_k}$ counts ordered tuples of isolated $q$--clusters, with $r_i$ distinct clusters whose rescaled translation plane models lie in $I_i$.

For an integrable function $F$ on $\Hgen$, define
\[
\EE_{\mathrm{Gen}}(F)\coloneqq\frac{1}{\Vol(\Hgen)}\int_{\Hgen}F\dVol.
\]
Thus $\EE_{\mathrm{Gen}}$ denotes expectation with respect to normalized Masur--Veech measure restricted to $\Hgen$.

\begin{proposition}
	\label{prop:cluster-incidence-count}
	We have
	\[
	\EE_{\mathrm{Gen}}(Y_{g,r_1,\ldots,r_k})
	=\frac{\Vol(\widehat\calH)}{q^K\Vol(\Hgen)}.
	\]
\end{proposition}

\begin{proof}
	Each ordered tuple counted by $Y_{g,r_1,\ldots,r_k}$ has exactly $q^K$ choices of roots. Thus the forgetful projection has $q^K Y_{g,r_1,\ldots,r_k}(X,\omega)$ points over $(X,\omega)\in\Hgen$.
\end{proof}

\begin{proposition}[Local measure preservation]
	\label{prop:collapse-fiber-product}
	On each local branch, $\Phi$ preserves Masur--Veech measure with respect to the product measure on $\calH'\times\prod_i(D_sI_i^\bullet)^{r_i}$:
	\[
	\dVol_{\widehat\calH}
	=\Phi^*\!\left(\dVol_{\calH'}\otimes
	\bigotimes_{i=1}^k(\dd\mu_q^\bullet)^{\otimes r_i}\right).
	\]
\end{proposition}

\begin{proof}
	Fix the naming and gluing choices in $\mathcal M$ locally. With these choices, opening reconstructs a unique preimage and is inverse to collapse. Thus $\Phi$ is locally one-to-one. We prove measure preservation directly in relative period coordinates. Put $\kappa=K(q-1)$. In the local model of each collapsed cluster, the segments joining each zero other than the root to its parent, the last zero before it on its shortest path from the root, form a tree with $q-1$ edges. Orient the $\kappa$ edges $e_1,\ldots,e_\kappa$ of these trees towards their roots. Choose an integral basis $\beta'_1,\ldots,\beta'_N$ of relative homology on the collapsed surface, and lift it through the opening to classes $\beta_1,\ldots,\beta_N$ on the original surface. Since the trees are contractible and their vertices are zeros, collapsing them gives a surjection $H_1(X,\Sigma;\ZZ)\to H_1(X',\Sigma';\ZZ)$ whose kernel is freely generated by the classes $[e_1],\ldots,[e_\kappa]$. In particular, the lifts $\beta_1,\ldots,\beta_N$ together with $e_1,\ldots,e_\kappa$ form an integral basis of $H_1(X,\Sigma;\ZZ)$. Write
	\[
	a_j=\int_{\beta'_j}\omega',\qquad b_j=\int_{\beta_j}\omega,
	\qquad z_i=\int_{e_i}\omega.
	\]
	Since $\omega=\omega'$ outside the opened disks and the tree periods are unchanged inside them, each lifted period differs from the collapsed one only by tree periods, so $b_j=a_j+L_j(z)$ for fixed integral linear combinations $L_j$ of the tree periods. Consequently, in these coordinates $\Phi$ is
	\[
	(b_1,\ldots,b_N,z)\longmapsto
	(b_1-L_1(z),\ldots,b_N-L_N(z),z).
	\]
	Its real Jacobian is $1$. Recall from \cref{subsec:translation-surfaces} that the Masur--Veech measure $\mu_{\mathrm{MV}}$ on the full stratum is Lebesgue measure in integral period coordinates. So $\Phi$ identifies $\mu_{\mathrm{MV}}$ with $\mu'_{\mathrm{MV}}\otimes m_\kappa$, where $\mu'_{\mathrm{MV}}$ is the Masur--Veech measure on the full collapsed stratum and $m_\kappa$ is Lebesgue measure on $\CC^\kappa$.
	
	To pass to unit area, note that since the $z_i$ are integral period coordinates on the rooted planes, $m_\kappa$ is the product measure $\bigotimes_{i=1}^k(\mu_q^\bullet)^{\otimes r_i}$. Let $d_{\calH}$ be the real dimension of the full stratum, so the collapsed one has dimension $d_{\calH}-2\kappa$. Let $B'$ be a Borel set of unit-area collapsed surfaces and $E\subset\prod_i(\calP_q^\bullet)^{r_i}$ a Borel set such that $B'\times E$ lies in the image of a local branch. Since $\Phi$ preserves area, $\Phi^{-1}(B'\times E)$ consists of unit-area surfaces. By definition, the extended map satisfies $\Phi(\lambda S)=(\lambda S',D_\lambda T)$ whenever $\Phi(S)=(S',T)$, so it maps $\Cone(\Phi^{-1}(B'\times E))$ bijectively onto $\Cone(B'\times E)$. 
	By the cone definition and since $\Phi$ preserves measure,
	\[
	\Vol\bigl(\Phi^{-1}(B'\times E)\bigr)=d_{\calH}\,\mu_{\mathrm{MV}}\bigl(\Cone(\Phi^{-1}(B'\times E))\bigr)=d_{\calH}\,(\mu'_{\mathrm{MV}}\otimes m_\kappa)(W),
	\]
	where $W=\Cone(B'\times E)$. Let $W_Y=\{T:(Y,T)\in W\}$ for a collapsed surface $Y$. By Tonelli,
	\[
	(\mu'_{\mathrm{MV}}\otimes m_\kappa)(W)=\int m_\kappa(W_Y)\,\dd\mu'_{\mathrm{MV}}(Y),
	\]
	and by polar coordinates, since $\Vol$ is defined from $\mu'_{\mathrm{MV}}$ by the cone, this equals
	\[
	\int_0^\infty\int m_\kappa(W_{\lambda S'})\,\lambda^{d_{\calH}-2\kappa-1}\,\dd\Vol(S')\,\dd\lambda,
	\]
	where the inner integral is over unit-area collapsed surfaces $S'$. Finally, $m_\kappa(W_{\lambda S'})=0$ unless $S'\in B'$ and $\lambda\in(0,1]$, in which case $W_{S'}=E$ and
	\[
	m_\kappa(W_{\lambda S'})=m_\kappa(D_\lambda W_{S'})=m_\kappa(D_\lambda E)=\lambda^{2\kappa}m_\kappa(E).
	\]
	Hence 
	\[
	\Vol\bigl(\Phi^{-1}(B'\times E)\bigr)=d_{\calH}\int_0^1\lambda^{2\kappa}m_\kappa(E)\,\lambda^{d_{\calH}-2\kappa-1}\Vol(B')\,\dd\lambda=\Vol(B')\,m_\kappa(E).
	\]
	Since products $B'\times E$ generate the Borel sets and both measures are $\sigma$--finite, $\Phi$ is locally measure preserving.
\end{proof}

The number of preimages is $\abs{\mathcal M}$, and the comparison of $\Vol(\widehat\calH)$ with the product volume is \cref{prop:uniform-openings}.

\begin{proposition}[Finite volume and local finiteness]
	\label{prop:plane-length-shell-volume}
	The space $\calP_q$ is locally compact, second countable, and Hausdorff; $\mu_q$ is locally finite, and diameter is locally bounded. Let $\calD(t)\subset\calP_q^\bullet$ be the rooted planes whose zeros have diameter at most $t$. There is a finite constant $C$ such that
	\[
	\mu_q^\bullet(\calD(t))=Ct^{2q-2},\qquad t\geq0.
	\]
	In particular, every Borel region of bounded diameter has finite measure. Moreover, every relatively compact subset of $\calP_q$, in particular every relatively compact open $\mu_q$--continuity set, has bounded diameter, finite $\mu_q$--measure, and almost surely finitely many points of $\Xi_g$. Finally, $\Xi_g$ is a measurable random counting measure on $\calP_q$.
\end{proposition}

\begin{proof}
	We first show that $\mu_q^\bullet(\calD(1))<\infty$. For a rooted plane, the relative periods from the root satisfy $\abs{u_j}\leq d(0,c_j)$, so planes in $\calD(1)$ have $\abs{u_j}\leq1$. On $\calP_q^{\bullet,\mathrm{n}}$, the periods $(u_1,\ldots,u_{q-1})$ are local coordinates in which the pullback of the measure is Lebesgue measure. Moreover, the map to $\CC^{q-1}$ given by these periods has fibers of size at most $(q+1)^{q-2}$, by \cref{rem:LL-count}. Hence
	\[
	\mu_q^\bullet(\calD(1))\leq\frac{(q+1)^{q-2}}{(q-1)!}\,\mathrm{Leb}\bigl\{u\in\CC^{q-1}:\abs{u_j}\leq1\text{ for all }j\bigr\}<\infty.
	\]
	
	By \cref{rem:plane-topology}, $\calP_q^\bullet$ is the quotient of a configuration space by a finite group of rotations, so it is locally compact, second countable and Hausdorff. The forgetful map $\calP_q^\bullet\to\calP_q$ is a finite orbifold cover, so the same holds for $\calP_q$. Finally, diameter is locally bounded. Near a given plane, write nearby planes as $(\CC,p(w)\dd w)$ with $p$ monic and root $0$. The straight segments between zeros in the $w$--coordinate have flat length $\int\abs{p(w)}\,\abs{\dd w}$, which is locally bounded because the coefficients and zeros of $p$ vary continuously. 
	
	For $\lambda>0$, multiplying the differential by $\lambda$ multiplies the diameter and every relative period by $\lambda$. It therefore gives a bijection $\calD(t)\to\calD(\lambda t)$ and scales Masur--Veech measure by $\lambda^{2(q-1)}$. Setting $C=\mu_q^\bullet(\calD(1))<\infty$, we obtain
	\[
	\mu_q^\bullet(\calD(t))=Ct^{2q-2},\qquad t\geq0,
	\]
	where $\calD(0)=\varnothing$. Since $I_i^\bullet\subset\calD(L)$, each $I_i^\bullet$ has finite $\mu_q^\bullet$--measure.
	
	For the Poisson criterion, let $I\subset\calP_q$ be relatively compact. Since diameter is locally bounded, $I$ has bounded diameter, so $\mu_q(I)<\infty$ by the volume formula. Each surface has only finitely many clusters, so $\Xi_g(I)<\infty$.
	
	For each fixed named $q$--tuple of zeros $V$, isolation is an open condition. Locally, fix a root in $V$ and transport paths in the defining disk from the root to the other zeros of $V$. By \cref{def:cluster-model}, the corresponding relative periods of $p_g(V)$ are the integrals of $\omega$ along these paths divided by $s$. Thus the map $(X,\omega)\mapsto p_g(V)$ is measurable on the locus where $V$ is isolated. Each surface has only finitely many $q$--clusters, so $\Xi_g$ is a measurable finite random counting measure.
\end{proof}

\begin{proposition}[Image and volume of the collapsing map]
	\label{prop:uniform-openings}
	Keep $B$ and the regions $I_i\subset\{\diam\leq L\}$ fixed as above. Set $G'_g=\calH'_{\Gen}(3B)$. Then
	\[
	\Phi(\widehat\calH)\supseteq_{\mathrm{a.e.}}
	G'_g\times\prod_{i=1}^k(D_sI_i^\bullet)^{r_i},
	\]
	where $E\supseteq_{\mathrm{a.e.}}F$ means that $F\setminus E$ has product Masur--Veech measure zero. Moreover,
	\[
	\Vol(\widehat\calH)
	=(1+o(1))\abs{\mathcal M}\,\Vol(\calH')\,
	s^{(2q-2)K}\prod_i\mu_q^\bullet(I_i^\bullet)^{r_i}.
	\]
\end{proposition}

\begin{proof}
	On $G'_g$, the selected zeros of order $q$ have pairwise disjoint closed balls of radius $3Bs/2$, which are embedded disks containing no other zeros. Opening a cluster cuts out a disk around the selected zero of order $q$, contained in its closed ball of radius $R=3Ls<Bs/2$, and glues in the corresponding disk of the plane $T_{i,j}$. Thus the annulus between the opened disk and the boundary of the ball of radius $3Bs/2$ has width greater than $Bs$ and contains no zeros. Inside each ball of radius $3Bs/2$, the opened surface is a region of the plane $T_{i,j}$, with exactly $q$ simple zeros. Hence, by the definition of the generic sets, the opened surface lies in $\Hgen$, so every prescribed plane tuple, with any naming and gluing choices, has a preimage in $\widehat\calH$.
	
	The opening argument applies to every choice in $\mathcal M$, so $\Phi$ has multiplicity $\abs{\mathcal M}$ on $G'_g\times\prod_i(D_sI_i^\bullet)^{r_i}$, up to null sets, and at most $\abs{\mathcal M}$ throughout its target. Integrating using local measure preservation from \cref{prop:collapse-fiber-product} gives
	\[
	\begin{aligned}
		\Vol(\widehat\calH)&\geq \abs{\mathcal M}\,\Vol(G'_g)\,
		s^{(2q-2)K}\prod_i\mu_q^\bullet(I_i^\bullet)^{r_i},\\
		\Vol(\widehat\calH)&\leq \abs{\mathcal M}\,\Vol(\calH')\,
		s^{(2q-2)K}\prod_i\mu_q^\bullet(I_i^\bullet)^{r_i}.
	\end{aligned}
	\]
	The measures $\mu_q^\bullet(I_i^\bullet)$ are finite by \cref{prop:plane-length-shell-volume}. Since the target strata are $(M+qK)$--bounded, \cref{thm:geometric-genericity} gives $\Vol(G'_g)/\Vol(\calH')\to1$ for the fixed buffer $3B$. The asymptotic formula follows.
\end{proof}

\begin{theorem}[Factorial moments of cluster counts]
	\label{thm:cluster-factorial-moments}
	For the fixed regions $I_1,\ldots,I_k$ and source generic set $\Hgen$ above, the count of disjoint tuples satisfies $J_{g,\mathbf r}(I_1,\ldots,I_k)=\prod_i(N_g(I_i))_{r_i}$ on $\Hgen$. For every fixed $r_1,\ldots,r_k\geq0$,
	\[
	\EE_{\mathrm{Gen}}\!\left[\prod_{i=1}^k(N_g(I_i))_{r_i}\right]
	\longrightarrow\prod_{i=1}^k[4^q\mu_q(I_i)]^{r_i}.
	\]
	The source generic set is independent of the $r_i$.
\end{theorem}

\begin{proof}
	On $\Hgen$, the isolation lemma \cref{lem:cluster-disk-isolation} gives $J_{g,\mathbf r}(I_1,\ldots,I_k)=Y_{g,r_1,\ldots,r_k}$. The case $K=0$ is immediate. For $K>0$, combine \cref{prop:cluster-incidence-count,prop:collapse-fiber-product,prop:uniform-openings} with the cardinality of $\mathcal M$ and the scaling $\mu_q^\bullet(D_sI_i^\bullet)=s^{2q-2}\mu_q^\bullet(I_i^\bullet)$. The coefficient multiplying $\prod_i\mu_q^\bullet(I_i^\bullet)^{r_i}$ is asymptotic to
	\[
	\frac{\Vol(\calH')}{\Vol(\calH)}
	\frac{n_g!}{(n_g-qK)!}
	\left(\frac{q+1}{q}\right)^K s^{(2q-2)K}
	\longrightarrow\left(\frac{4^q}{q}\right)^K.
	\]
	This uses $n_g\sim2g$, $s^{2q-2}=g^{-q}$, the ratio of stratum volumes tends to $(2^q/(q+1))^K$, and $\Vol(\Hgen)/\Vol(\calH)\to1$. Using $\mu_q^\bullet(I_i^\bullet)=q\mu_q(I_i)$ gives the asserted limit, with the intensity constant $4^q$ of \cref{thm:tree-Poisson}. Regions of measure zero have zero moments by the same calculation.
\end{proof}

\subsection{Proofs of the main results}
\label{subsec:main-proofs}

\begin{proof}[Proof of \cref{thm:tree-Poisson}]
	Apply \cref{thm:axiomatic-poisson} to $\Xi_g$ on $\calP_q$ with intensity $4^q\mu_q$, where the objects are the isolated $q$--clusters, marked by $p_g$, and two clusters are disjoint if they have no zeros in common. Measurability and finiteness are checked in \cref{prop:plane-length-shell-volume}. Let $\mathbf I=(I_1,\ldots,I_m)$ be pairwise disjoint sets of bounded diameter, either the given $A_j$ or relatively compact open $\mu_q$--continuity sets, which have bounded diameter by \cref{prop:plane-length-shell-volume}. Choose $L$ with $\diam\leq L$ on $\bigcup_j I_j$, and set $\Gen_g(\mathbf I)=\calH_{\Gen}(10L)$. Then \textnormal{(A1)} is \cref{thm:geometric-genericity}, \textnormal{(A2)} is the last statement of \cref{lem:cluster-disk-isolation}, and \textnormal{(A3)} is \cref{thm:cluster-factorial-moments}. \Cref{thm:axiomatic-poisson} gives both the joint counts and the vague convergence. The last assertion follows from \cref{thm:geometric-genericity,lem:cluster-disk-isolation}.
\end{proof}

\begin{proof}[Proof of \cref{cor:measurable-statistics}]
	By \cref{prop:plane-length-shell-volume}, $\nu_f$ is locally finite, since $f^{-1}(K)$ has bounded diameter for every compact $K\subset F$. Let $A_1,\ldots,A_m\subset F$ be pairwise disjoint relatively compact Borel sets. Their preimages $f^{-1}(A_j)$ are pairwise disjoint and have bounded diameter, and $f_*(\Xi_g|_{\calC})(A_j)=\Xi_g(f^{-1}(A_j))$. So \cref{thm:tree-Poisson} applies to them, which gives the joint counts. The vague convergence follows from the second part of \cref{thm:axiomatic-poisson}, since relatively compact open $\nu_f$--continuity sets have preimages of bounded diameter.
\end{proof}

\begin{proof}[Proof of \cref{thm:starcluster-Poisson}]
	Since a spanning tree joins every pair of zeros, $\diam(T)\leq\ell(T)$, so $\ell^{-1}([0,t])$ has bounded diameter for every $t\geq0$. Thus \cref{cor:measurable-statistics} applies to $f=\ell|_{\calC}$ and $F=[0,\infty)$, and gives $\xi_{\calC,g}=\ell_*(\Xi_g|_{\calC})\Longrightarrow\PPP(\Lambda_\calC)$ with $\Lambda_\calC=4^q\ell_*(\mu_q|_{\calC})$. Since $\mu_q$ is Lebesgue measure in the $q-1$ complex period coordinates and $D_r$ multiplies every period by $r$,
	\[
	\mu_q(D_rA)=r^{2q-2}\mu_q(A)\qquad\text{for every Borel }A\subset\calP_q\text{ and }r>0.
	\]
	Moreover $\ell(D_rT)=r\,\ell(T)$ and $\calC$ is scaling-invariant, so $\calC\cap\{\ell\leq t\}=D_t\bigl(\calC\cap\{\ell\leq1\}\bigr)$ for $t>0$. Hence
	\[
	\Lambda_\calC([0,t])=4^q\mu_q\bigl(\calC\cap\{\ell\leq t\}\bigr)=4^q\mu_q\bigl(\calC\cap\{\ell\leq 1\}\bigr)\,t^{2q-2}=c_\calC\,t^{2q-2}
	\]
	for $t>0$, and also for $t=0$ since $\ell>0$ on $\calP_q$.
\end{proof}

\section{Calculations}\label{calculations}

In this section $q=3$, and we compute the constants of \cref{thm:threecluster-Poisson}.

Outside a $\mu_3$--null set, a plane $T\in\calP_3$ has a unique shortest spanning tree, consisting of two saddle connections of different lengths from a \emph{middle zero} $m$ to the other two zeros, which meet at $m$ at angles different from $\pi$, since ties between lengths and angles equal to $\pi$ are conditions of real codimension one in period coordinates. Let $u_1,u_2\in\CC$ be their holonomy vectors, labelled so that $\abs{u_1}<\abs{u_2}$. The two saddle connections form an integral basis of relative homology, so their holonomies $(u_1,u_2)$ are period coordinates on $\calP_3$ in which $\mu_3$ is Lebesgue measure on $\CC^2$, and $\ell(T)=\abs{u_1}+\abs{u_2}$.

The two saddle connections cut the cone angle $4\pi$ at $m$ into two angles. We say that $T$ is a \emph{triangle $3$--cluster}, with configuration $\cherry$, if one of these angles is less than $\pi$. Then the other two zeros are joined by a segment with holonomy $u_2-u_1$, and the tree above is the shortest spanning tree exactly when $\abs{u_2-u_1}\geq\abs{u_2}$. We say that $T$ is a \emph{line $3$--cluster}, with configuration $\midthreeline$, if both angles are greater than $\pi$. Then the shortest path between the other two zeros passes through $m$, and the tree above is always the shortest spanning tree.

Let $\theta\in(0,2\pi)$ be the angle from $u_1$ to $u_2$ in $\CC$. The second saddle connection leaves $m$ at angle $\theta$ or $\theta+2\pi$ from the first, which divides the cone angle into $\{\theta,4\pi-\theta\}$ or $\{\theta+2\pi,2\pi-\theta\}$. For almost every $(u_1,u_2)$, exactly one of these contains an angle less than $\pi$. So each pair $(u_1,u_2)$ arises from one line $3$--cluster, and from one triangle $3$--cluster when $\abs{u_2-u_1}\geq\abs{u_2}$.

For $q=3$, \cref{rem:LL-count} gives exactly $(q+1)^{q-2}=4$ rooted planes with named zeros and given generic periods. Forgetting the root and the names is $q!$--to--one both on planes and on periods, so there are also exactly $4$ planes in $\calP_3$ with a given generic set of critical values, up to a common translation, and we check that the description above accounts for all of them. Each of these planes has a middle zero $m$, and $(u_1,u_2)$ are the critical values relative to the value at $m$. Each of the $3$ critical values can be the value at $m$, and each choice gives one line $3$--cluster. The condition $\abs{u_2-u_1}\geq\abs{u_2}>\abs{u_1}$ says that the value at $m$ is opposite the longest side of the triangle of critical values, which holds for exactly one choice and gives one triangle $3$--cluster. These $3+1=4$ planes are pairwise non-isomorphic, since they differ in the critical value at the middle zero or in the angle configuration there. Hence they are all the planes with these critical values, and the parametrization above covers $\calP_3$ up to a null set.

For the line configuration, using that $\{z\in\CC^k:\sum_i\abs{z_i}\leq1\}$ has volume $(2\pi)^k/(2k)!$,
\begin{equation}\label{eq:mu-line}
	\mu_3\bigl(\midthreeline\cap\{\ell\leq1\}\bigr)
	=\mathrm{Leb}\bigl\{\abs{u_1}<\abs{u_2},\ \abs{u_1}+\abs{u_2}\leq1\bigr\}
	=\frac12\cdot\frac{(2\pi)^2}{4!}=\frac{\pi^2}{12}.
\end{equation}
For the triangle configuration, write $a=\abs{u_1}$ and $b=\abs{u_2}$. The condition $\abs{u_2-u_1}\geq\abs{u_2}$ reads $\cos\theta\leq a/(2b)$, which holds for a set of $\theta$ of measure $2\bigl(\pi-\arccos(a/(2b))\bigr)$. Hence, in polar coordinates and integrating also over $\arg u_1$,
\begin{align*}
	\mu_3\bigl(\cherry\cap\{\ell\leq1\}\bigr)
	&=\mathrm{Leb}\bigl\{\abs{u_1}<\abs{u_2},\ \abs{u_1}+\abs{u_2}\leq1,\ \abs{u_2-u_1}\geq\abs{u_2}\bigr\}\\
	&=4\pi\int_{\substack{0<a<b\\ a+b\leq1}}\Bigl(\pi-\arccos\frac{a}{2b}\Bigr)ab\,\dd a\,\dd b.
\end{align*}

An elementary computation, substituting $a=tb$ and integrating by parts in $t$, gives
\begin{equation}\label{eq:mu-cherry}
	\mu_3\bigl(\cherry\cap\{\ell\leq1\}\bigr)
	=\frac{\pi}{72}\Bigl(24+2\pi-7\sqrt3-\frac{20}{\sqrt3}\log\frac{2+\sqrt3}{2}\Bigr)\approx0.4780.
\end{equation}
Recall from \cref{thm:starcluster-Poisson} that $c_\calC=4^3\mu_3(\calC\cap\{\ell\leq1\})$ for a configuration $\calC\subset\calP_3$. Hence, by \eqref{eq:mu-line} and \eqref{eq:mu-cherry},
\begin{align*}
	c_\threeline&{}=4^3\mu_3\bigl(\midthreeline\cap\{\ell\leq1\}\bigr)=\frac{16\pi^2}{3}\approx52.6378901391,\\
	c_\cherry&{}=4^3\mu_3\bigl(\cherry\cap\{\ell\leq1\}\bigr)=\frac{8\pi}{9}\Bigl(24+2\pi-7\sqrt3-\frac{20}{\sqrt3}\log\frac{2+\sqrt3}{2}\Bigr)\approx30.5940410885.
\end{align*}
Since $\cherry$ and $\midthreeline$ cover $\calP_3$ up to a $\mu_3$--null set, $c_3=c_{\calP_3}=c_\cherry+c_\threeline\approx83.2319312276$. This proves \cref{thm:threecluster-Poisson}.

\section*{Declaration of AI Use}

The authors used Claude Opus 5.5 (Anthropic) and GPT-6.2 Astra (OpenAI) to check proofs, proofread, assist in writing parts of some proofs, convert author-provided figure designs into TikZ, and locate and check sources.


\begin{thebibliography}{NWX23}
    	
    	\bibitem[Agg19]{agg19}
    	Amol Aggarwal.
    	\newblock Large genus asymptotics for volumes of strata of abelian
    	differentials, 2019.
    	
    	\bibitem[AM25]{anan2025}
    	Nalini Anantharaman and Laura Monk.
    	\newblock Friedman-ramanujan functions in random hyperbolic geometry and
    	application to spectral gaps ii, 2025.
    	
    	\bibitem[BRV26]{BR26}
    	Lewis Bowen, Kasra Rafi, and Hunter Vallejos.
    	\newblock Benjamini-schramm limits of high genus translation surfaces, 2026.
    	
    	\bibitem[D{\'e}n59]{Denes59}
    	J{\'o}zsef D{\'e}nes.
    	\newblock The representation of a permutation as the product of a minimal
    	number of transpositions, and its connection with the theory of graphs.
    	\newblock {\em Magyar Tud. Akad. Mat. Kutat{\'o} Int. K{\"o}zl.}, 4:63--71,
    	1959.
    	
    	\bibitem[EMZ04]{EMZ03}
    	Alex Eskin, Howard Masur, and Anton Zorich.
    	\newblock Moduli spaces of abelian differentials: The principal boundary,
    	counting problems and the siegel--veech constants, 2004.
    	
    	\bibitem[EO01]{EO01}
    	Alex Eskin and Andrei Okounkov.
    	\newblock Asymptotics of numbers of branched coverings of a torus and volumes
    	of moduli spaces of holomorphic differentials.
    	\newblock {\em Inventiones Mathematicae}, 145(1):59–103, July 2001.
    	
    	\bibitem[EZ15]{EZ15}
    	Alex Eskin and Anton Zorich.
    	\newblock Volumes of strata of abelian differentials and siegel–veech
    	constants in large genera.
    	\newblock {\em Arnold Mathematical Journal}, 1(4):481–488, November 2015.
    	
    	\bibitem[FS26]{FS26}
    	Kai Fu and Anthony Sanchez.
    	\newblock Point processes and gap statistics for translation surfaces, 2026.
    	\newblock arXiv:2610.17277.
    	
    	\bibitem[Hur91]{Hurwitz1891}
    	Adolf Hurwitz.
    	\newblock {\"U}ber {R}iemann'sche {F}l{\"a}chen mit gegebenen
    	{V}erzweigungspunkten.
    	\newblock {\em Mathematische Annalen}, 39:1--61, 1891.
    	
    	\bibitem[KZ03]{KZ03}
    	Maxim Kontsevich and Anton Zorich.
    	\newblock Connected components of the moduli spaces of {A}belian differentials
    	with prescribed singularities.
    	\newblock {\em Invent. Math.}, 153(3):631--678, 2003.
    	
    	\bibitem[Loo74]{Looijenga74}
    	Eduard Looijenga.
    	\newblock The complement of the bifurcation variety of a simple singularity.
    	\newblock {\em Invent. Math.}, 23:105--116, 1974.
    	
    	\bibitem[LZ04]{LZ04}
    	Sergei~K. Lando and Alexander~K. Zvonkin.
    	\newblock {\em Graphs on Surfaces and Their Applications}, volume 141 of {\em
    		Encyclopaedia of Mathematical Sciences}.
    	\newblock Springer-Verlag, Berlin, 2004.
    	\newblock With an appendix by Don B. Zagier.
    	
    	\bibitem[Mas82]{masur82}
    	Howard Masur.
    	\newblock Interval exchange transformations and measured foliations.
    	\newblock {\em Annals of Mathematics}, 115(1):169--200, 1982.
    	
    	\bibitem[Mir08]{mirz}
    	Maryam Mirzakhani.
    	\newblock Growth of the number of simple closed geodesics on hyperbolic
    	surfaces.
    	\newblock {\em Annals of Mathematics - ANN MATH}, 168:97--125, 07 2008.
    	
    	\bibitem[Mir13]{mirz13}
    	Maryam Mirzakhani.
    	\newblock {Growth of Weil-Petersson Volumes and Random Hyperbolic Surface of
    		Large Genus}.
    	\newblock {\em Journal of Differential Geometry}, 94(2):267 -- 300, 2013.
    	
    	\bibitem[Mon22]{Monk_2022}
    	Laura Monk.
    	\newblock Benjamini–schramm convergence and spectra of random hyperbolic
    	surfaces of high genus.
    	\newblock {\em Analysis \& PDE}, 15(3):727–752, June 2022.
    	
    	\bibitem[MP19]{Mirz19}
    	Maryam Mirzakhani and Bram Petri.
    	\newblock Lengths of closed geodesics on random surfaces of large genus.
    	\newblock {\em Commentarii Mathematici Helvetici}, 94(4):869–889, December
    	2019.
    	
    	\bibitem[MRR26]{MRR25}
    	Howard Masur, Kasra Rafi, and Anja Randecker.
    	\newblock Lengths of saddle connections on random translation surfaces of large
    	genus.
    	\newblock {\em Comment. Math. Helv.}, 2026.
    	\newblock Published online first.
    	
    	\bibitem[NWX23]{Nie_2023}
    	Xin Nie, Yunhui Wu, and Yuhao Xue.
    	\newblock Large genus asymptotics for lengths of separating closed geodesics on
    	random surfaces.
    	\newblock {\em Journal of Topology}, 16(1):106–175, January 2023.
    	
    	\bibitem[Ran25]{Ran25}
    	Anja Randecker.
    	\newblock Large-genus asymptotics of saddle connection siegel-veech constants,
    	2025.
    	
    	\bibitem[RZ26]{RZ26}
    	Kasra Rafi and Anton Zorich.
    	\newblock Geometry of random flat spheres in the minimal stratum, 2026.
    	\newblock Preprint.
    	
    	\bibitem[Vee82]{veech82}
    	William~A. Veech.
    	\newblock Gauss measures for transformations on the space of interval exchange
    	maps.
    	\newblock {\em Annals of Mathematics}, 115(2):201--242, 1982.
    	
    	\bibitem[Vee98]{Vee98}
    	William~A. Veech.
    	\newblock Siegel measures.
    	\newblock {\em Annals of Mathematics}, 148(3):895--944, 1998.
    	
    	\bibitem[Zor06]{Zor06}
    	Anton Zorich.
    	\newblock Flat surfaces.
    	\newblock In {\em Frontiers in Number Theory, Physics, and Geometry {I}}, pages
    	437--583. Springer, Berlin, 2006.
    	
    \end{thebibliography}
    \bibliographystyle{alpha}

\end{document}